\documentclass[11pt,a4paper]{article}
\usepackage[T1]{fontenc}
\usepackage{lmodern}
\usepackage{amsmath,amssymb,amsthm,mathtools}
\usepackage{microtype,needspace}
\newif\ifreviewlines
\reviewlinesfalse
\ifreviewlines
  \usepackage[mathlines]{lineno}
  \AtBeginDocument{\linenumbers}
\fi
\usepackage[margin=25mm,headheight=14pt,headsep=6mm,footskip=11mm]{geometry}
\usepackage[authoryear,round]{natbib}
\setcitestyle{aysep={},yysep={,},notesep={, }}
\usepackage{fancyhdr}
\usepackage{xcolor}
\usepackage{xurl}
\usepackage[unicode,hidelinks]{hyperref}
\hypersetup{
  pdftitle={Higson Coronas and Coarse Ends of Polish Groups},
  pdfauthor={Hussain Al-Rasheed}
}
\newcommand{\DOI}[1]{\url{https://doi.org/#1}}

\newtheorem{theorem}{Theorem}[section]
\newtheorem{proposition}[theorem]{Proposition}
\newtheorem{lemma}[theorem]{Lemma}
\newtheorem{corollary}[theorem]{Corollary}
\theoremstyle{definition}
\newtheorem{definition}[theorem]{Definition}
\newtheorem{example}[theorem]{Example}
\newtheorem{remark}[theorem]{Remark}
\newtheorem*{genericremark}{Remark}
\newtheorem*{example*}{Example}
\newcommand{\B}{\mathcal B}
\newcommand{\CC}{\mathcal C}
\newcommand{\EE}{\mathcal E}
\DeclareMathOperator{\Ends}{Ends}
\DeclareMathOperator{\Clop}{Clop}
\newcommand{\Nstar}{\mathbb N^*}
\DeclareMathOperator{\diam}{diam}
\DeclareMathOperator{\CB}{CB}
\DeclareMathOperator{\PMap}{PMap}
\DeclareMathOperator{\Map}{Map}
\DeclareMathOperator{\Aut}{Aut}
\DeclareMathOperator{\Sym}{Sym}
\newcommand{\symdiff}{\mathbin{\triangle}}

\title{Higson Coronas and Coarse Ends of Polish Groups}
\author{Hussain Al-Rasheed}
\date{}

\begin{document}
\thispagestyle{plain}
\begin{center}
{\LARGE\bfseries Higson Coronas and \\[3pt] Coarse Ends of Polish Groups\par}

\vspace{10pt}
{\large\bfseries Hussain Al-Rasheed\par}
\vspace{5pt}
{\small
General Studies Department, Jubail Industrial College,\\
Royal Commission for Jubail and Yanbu, Jubail Industrial City 31961, Saudi Arabia\\[3pt]
Corresponding author \enspace\href{mailto:rashedhs@rcjy.edu.sa}{\nolinkurl{rashedhs@rcjy.edu.sa}}
\quad ORCID \enspace\href{https://orcid.org/0009-0008-1970-4493}{0009-0008-1970-4493}\par}
\end{center}

\begin{abstract}
Let $G$ be a separable metrizable group with its intrinsic left coarse structure. We study the full Higson corona defined by all bounded slowly oscillating functions, without assuming continuity or measurability. The corona is empty if $G$ is coarsely bounded (CB) and a singleton if $G$ has no CB identity neighborhood. The latter conclusion holds without separability.

If $G$ is unbounded and has a CB identity neighborhood, the corona has weight $\mathfrak c=2^{\aleph_0}$ and cardinality $2^{\mathfrak c}$. Its connected components are singletons if every CB set generates a CB subgroup. Otherwise every component contains a closed copy of $\beta\mathbb N$, even over ends that are not $G_\delta$ points. We apply the singleton criterion to mapping class groups of infinite graphs and surfaces.

A coarsely geodesic group has two coarse ends precisely when it contains an infinite cyclic subgroup of bounded index whose bounded subsets are finite. A CB-generated Polish group with an open commensurated CB subgroup has more than one coarse end if and only if it admits a nontrivial open splitting over a CB subgroup. Without commensuration the forward implication can fail. The group of order automorphisms of $\mathbb Q$ commuting with unit translation has two coarse ends and an open CB subgroup, yet its underlying abstract group has Serre's property~\textup{(FA)}.
\end{abstract}


\hspace*{\parindent}Secondary 20E08, 22A05, 51F30, 54D35, 54H11, 57K20

\section{Introduction}

The group $\mathbb Z^2$ has one coarse end, yet its full Higson corona has $2^{\mathfrak c}$ points, where $\mathfrak c=2^{\aleph_0}$. Coarse ends record separations outside bounded sets. The full corona also records the limiting values of bounded slowly oscillating functions. When does every such function have a unique limit at infinity? How large can the fiber over a single end be?

A subset of a topological group $G$ is \emph{coarsely bounded} (CB) if it has finite diameter in every continuous left-invariant pseudometric on $G$ \citep{Rosendal}. These sets form the intrinsic bornology $\CB(G)$. We call $G$ \emph{locally CB} if it has a CB identity neighborhood. Write $\nu_{\mathrm{CB}}(G)$ for the full Higson corona of the associated left coarse structure. Its algebra consists of all bounded slowly oscillating functions modulo those vanishing at infinity relative to $\CB(G)$. We require neither continuity nor measurability.

\subsection*{The size of the corona}
For every separable metrizable group $G$, Theorems~\ref{thm:nonlocal-corona} and~\ref{thm:corona-trichotomy} give
\[
 |\nu_{\mathrm{CB}}(G)|=
 \begin{cases}
 0 & \text{if $G$ is CB},\\
 1 & \text{if $G$ is not locally CB},\\
 2^{\mathfrak c} & \text{if $G$ is locally CB and unbounded}.
 \end{cases}
\]
This applies in particular to Polish groups. The conclusion for groups that are not locally CB requires only metrizability. Let $f$ be bounded and slowly oscillating. For each $\varepsilon>0$, the points $x$ at which every neighborhood contains a point $y$ with $|f(y)-f(x)|\ge\varepsilon$ form a CB set. We prove this using right translations by elements converging to the identity. If $G$ is not locally CB, no nonempty open set is CB. For any two points outside the exceptional set, a single right translation then shows that their values differ by less than $3\varepsilon$. If $G$ is also Baire, $f$ is constant on a dense comeager set. Remark~\ref{rem:continuous-corona} compares this conclusion with the corresponding
result for continuous functions and the precompact bornology.

In the third case, a compatible left-invariant metric induces the intrinsic
coarse structure. The cardinality follows from the general formula for
unbounded ordinal balleans \citep[Theorem~4.2]{PS}. The corona has weight
$\mathfrak c$, and every nonempty $G_\delta$ subset contains a closed copy
of $\Nstar=\beta\mathbb N\setminus\mathbb N$
\citep[Theorem~1(i), (ii), (iv)]{Protasov2011}. We give a direct proof
by radial interpolation and adapt it to the fiber over an arbitrary coarse end.

\subsection*{The fiber over a coarse end}
For every group bornology $\B$, the space of coarse ends is the quotient of $\nu_\B(G)$ by connected components (Proposition~\ref{prop:components}). We call coarsely clopen sets \emph{coarse cuts}. If countably many coarse cuts determine an end, its fiber is a $G_\delta$ set and the preceding result applies. For the free group of countably infinite rank, some fibers contain no nonempty $G_\delta$ subset of the ambient corona. Theorem~\ref{thm:component-dichotomy} applies to all fibers when $G$ is unbounded, locally CB, separable and metrizable.
\begin{quote}
If every CB set generates a CB subgroup, all components are singletons. If some CB set generates an unbounded subgroup, every component contains a closed copy of $\beta\mathbb N$ and has cardinality $2^{\mathfrak c}$.
\end{quote}
In the first case, the conclusion follows from the zero-dimensionality
criterion for metric coronas \citep[Theorem~3.1]{BCZ}. In the second, every
unbounded coarse cut meets all sufficiently distant shells of a fixed width.
The threshold may depend on the cut. Applying this fact to finite intersections of cuts, we interpolate arbitrary bounded sequences in the fiber over any prescribed end.

\subsection*{Ends and splittings}
Section~\ref{sec:prelim} compares the descriptions of coarse ends by
entourages and by covers. Section~\ref{sec:one-ended} proves the results on
coronas, applies them to mapping class groups, and gives a singleton criterion
in terms of intersections of conjugate subgroups. In
Section~\ref{sec:classification} we compare coarse ends with metric ends and
prove that a coarsely geodesic group is two-ended precisely when it has an
infinite cyclic subgroup of bounded index whose bounded subsets are exactly
the finite sets.

Sections~\ref{sec:trees} and~\ref{sec:stallings} relate ends to splittings. Any Polish group admitting a nontrivial open splitting over a CB subgroup has more than one coarse end. We prove the converse for CB-generated Polish groups with an open commensurated CB subgroup $U$. Applying the graph splitting theorem \citep{KMtop} to a locally
finite coset graph yields an abstract splitting. We then show that every
nontrivial splitting over a subgroup commensurable with $U$ is open. Rosendal's two-ended group $\Aut_{\mathbb Z}(\mathbb Q)$ illustrates why commensuration matters. It has an open CB subgroup, yet every action of the abstract group on a simplicial tree without inversions fixes a vertex (Proposition~\ref{prop:periodic-orders}).

\section{Group bornologies, coarse spaces, and coarse ends}\label{sec:prelim}

We use the entourage description of coarse structures \citep{Roe}
and impose no topological properness assumption. A \emph{coarse structure} $\EE$ on a set $X$ is a family of subsets of $X\times X$ containing the diagonal and closed under subsets, finite unions, inverses, and compositions. Its members are \emph{entourages}, and $(X,\EE)$ is a \emph{coarse space}. Our conventions are
\[
E^{-1}\coloneqq\{(y,x):(x,y)\in E\},\qquad
E\circ F\coloneqq\{(x,z):(x,y)\in E,\ (y,z)\in F\text{ for some }y\}.
\]

\begin{definition}
A \emph{group bornology} on a group $G$ is a family $\B\subseteq\mathcal P(G)$ containing all finite subsets and closed under subsets, finite unions, inverses, and products. Members of $\B$ are called \emph{bounded}. The associated \emph{left coarse structure} on $G$ has basic entourages
\[
E_B\coloneqq\{(x,y)\in G\times G:x^{-1}y\in B\},\qquad B\in\B.
\]
Subgroups carry the induced bornology unless otherwise specified. We call $G$ \emph{coarsely locally elliptic} if $\langle B\rangle$ is bounded for every $B\in\B$. Equivalently, the bounded subgroups are cofinal in $\B$.
\end{definition}

We have $E_B^{-1}=E_{B^{-1}}$, $E_B\circ E_C=E_{BC}$, and $E_{\{e\}}$ is the diagonal. A set $A\subseteq G$ is bounded for this coarse structure if $A\times A$ is an entourage, equivalently if $A^{-1}A\in\B$. This is equivalent to $A\in\B$ since $A\subseteq a(A^{-1}A)$ for any $a\in A$. Left translations preserve each basic entourage. Right translations preserve the coarse structure because $\B$ is invariant under conjugation.

\begin{definition}
A subset $U\subseteq G$ is \emph{coarsely clopen}, or a \emph{coarse cut}, if $UB\setminus U\in\B$ for every $B\in\B$. Let $\CC(G)$ denote the family of all coarsely clopen subsets. Write $U\sim V$ if $U\symdiff V\in\B$, and define the quotient Boolean algebra
\[
\mathfrak E(G)\coloneqq\CC(G)/\B.
\]
The \emph{space of coarse ends} $\Ends(G)$ is the Stone space of $\mathfrak E(G)$. The zero Boolean algebra has empty Stone space. A coarse cut $U$ is \emph{nontrivial} if both $U$ and $U^c$ are unbounded.
\end{definition}

The inclusion
\[
(U^cB\setminus U^c)\subseteq(UB^{-1}\setminus U)B
\]
gives closure under complements. Since finite unions of coarse cuts are coarse cuts, $\CC(G)$ is a Boolean algebra with ideal $\B$. Thus ends correspond to maximal families of coarse cuts whose finite intersections are unbounded. An atom of $\mathfrak E(G)$ is the class of an unbounded coarse cut containing no two disjoint unbounded coarse cuts. Atoms correspond to isolated points of $\Ends(G)$.

For every coarse cut $U$ and $g\in G$, the set $Ug\symdiff U$ is bounded, whereas $gU\symdiff U$ may be unbounded. In the free group $F(a,b)$ with the finitary bornology (bounded sets are finite), the half-tree $U$ of reduced words starting with $a$ is coarsely clopen, yet $bU$ and $U$ are disjoint and unbounded. Left translations act by automorphisms on $\mathfrak E(G)$ and by homeomorphisms on $\Ends(G)$.

Conversely, boundedness of $Ug\symdiff U$ for each $g$ need not imply coarse clopenness. Keep $U$ and declare a set bounded if its image under the homomorphism $F(a,b)\to\mathbb Z$ sending $a$ to $0$ and $b$ to $1$ is finite. Each $Ug\symdiff U$ remains finite. Yet $B=\{b^na^{-1}b^{-n}:n\ge1\}$ is bounded and
\[
 (ab^{-n})(b^na^{-1}b^{-n})=b^{-n}\in UB\setminus U .
\]
The images $-n$ show that $UB\setminus U$ is unbounded.

\begin{proposition}\label{prop:zero}
For any group bornology, $\Ends(G)=\varnothing$ if and only if $G\in\B$.
\end{proposition}
\begin{proof}
The Stone space is empty exactly when its Boolean algebra is zero. This occurs precisely when $[G]=0$, that is, $G\in\B$.
\end{proof}

Thus a compact group with its relatively compact bornology has no coarse ends. The same holds for a compact Polish group with its intrinsic CB bornology.

\subsection{Correspondence with uniformly bounded covers}
Uniformly bounded covers and entourages give equivalent descriptions of a
coarse structure \citep{DH}. For $e\in B\in\B$ put
$\mathcal U_B\coloneqq\{gB:g\in G\}$. A cover $\mathcal U$ is uniformly
bounded if $\bigcup_{U\in\mathcal U}U\times U\subseteq E_D$ for some
$D\in\B$, or equivalently if it refines some $\mathcal U_B$.

Write $\operatorname{st}(A,\mathcal U)$ for the union of the members of
$\mathcal U$ meeting $A$. The cover definition of coarse clopenness \citep{DMR}
requires the stars of $A$ and $A^c$ to have bounded intersection
for every uniformly bounded cover $\mathcal U$.

\begin{proposition}\label{prop:dictionary}
A subset $A\subseteq G$ is coarsely clopen in the cover sense if and only
if $AB\setminus A\in\B$ for every $B\in\B$. The two definitions yield the
same quotient Boolean algebra and the same space of coarse ends.
\end{proposition}
\begin{proof}
It suffices to test the covers $\mathcal U_B$, since refinement can only
shrink stars. For $D=B^{-1}B$ we have
$\operatorname{st}(A,\mathcal U_B)=AD$. The intersection of the stars
of $A$ and $A^c$ is therefore contained in
\[
(AD\setminus A)\cup(A^cD\setminus A^c).
\]
If $A$ is a coarse cut, so is $A^c$, and this union is bounded.
Conversely, since $e\in B$, the intersection contains $AB\setminus A$.
For an arbitrary bounded $B$ we may first adjoin $e$. Thus the two
definitions give the same cuts and the same ideal of bounded sets.
\end{proof}

The identity $\bigcup_{g\in G}(gB\times gB)=E_{B^{-1}B}$ gives cofinality in both descriptions. Changing the bornology can change the end space (Example~\ref{ex:freecounter}).

\subsection{Coarse equivalences and bounded index}
A coarse space $(X,\EE)$ is \emph{coarsely connected} if $\{(x,y)\}\in\EE$ for all $x,y\in X$. A set $B\subseteq X$ is \emph{bounded} if $B\times B\in\EE$. In a coarsely connected space the bounded sets form an ideal $\B_X$. Write
\[
E[U]\coloneqq\{y\in X:(x,y)\in E\text{ for some }x\in U\}.
\]
A subset $U$ is a \emph{coarse cut} if $E[U]\setminus U\in\B_X$ for every $E\in\EE$. Its complement is also a coarse cut, since
\[
 E[U^c]\setminus U^c\subseteq E[E^{-1}[U]\setminus U],
\]
and $E[B]\times E[B]\subseteq E^{-1}\circ(B\times B)\circ E$ for bounded $B$. Thus coarse cuts form a Boolean algebra $\CC(X)$. Write $\mathfrak E(X)\coloneqq\CC(X)/\B_X$ and denote its Stone space by $\Ends(X)$. Every group with a group bornology and every connected graph with its path metric is coarsely connected. The identity $E_B[U]=UB$ recovers the group definition.

A map $f:X\to Y$ is \emph{bornologous} if $(f\times f)(E)\in\EE_Y$ for every $E\in\EE_X$, and \emph{coarsely proper} if inverse images of bounded sets are bounded. Maps $f,f':X\to Y$ are \emph{close} if $\{(f(x),f'(x)):x\in X\}\in\EE_Y$. A \emph{coarse equivalence} is a bornologous map $f$ admitting a bornologous map $g:Y\to X$ such that $gf$ and $fg$ are close to the respective identities. Such an $f$ is coarsely proper. Indeed, for bounded $B\subseteq Y$, closeness of $gf$ to the identity puts $f^{-1}(B)$ in an entourage neighborhood of the bounded set $g(B)$.

\begin{lemma}\label{lem:invariance}
A coarse equivalence $f:X\to Y$ between coarsely connected coarse spaces induces a Boolean isomorphism
\[
 f^*:\mathfrak E(Y)\longrightarrow\mathfrak E(X),\qquad
 [U]\longmapsto [f^{-1}(U)],
\]
and hence a homeomorphism $\Ends(X)\to\Ends(Y)$.
\end{lemma}
\begin{proof}
Let $f:X\to Y$ be bornologous and coarsely proper, let $U$ be a coarse cut in $Y$, and let $E\in\EE_X$. For $F\coloneqq(f\times f)(E)$,
\[
f\bigl(E[f^{-1}(U)]\setminus f^{-1}(U)\bigr)\subseteq F[U]\setminus U.
\]
Since the right side is bounded and $f$ is coarsely proper, $f^{-1}(U)$ is a coarse cut. Pullback also preserves bounded sets, so it induces a Boolean homomorphism on the quotients.

If $f'$ is close to $f$, put $D\coloneqq\{(f(x),f'(x)):x\in X\}$ and $D'\coloneqq D\cup D^{-1}$. A point of $f^{-1}(U)\symdiff(f')^{-1}(U)$ maps under $f$ into
\[
(D'[U]\setminus U)\cup(D'[U^c]\setminus U^c),
\]
a bounded set. Thus close maps induce the same pullback. For a coarse equivalence and its coarse inverse the pullbacks are therefore inverse Boolean isomorphisms. Stone duality gives the homeomorphism.
\end{proof}

A subgroup $H\le G$ has \emph{bounded index} if $G=HD$ for some $D\in\B$. This agrees with finite index for the finitary bornology but can be weaker in general. Two subgroups are \emph{commensurable} if their intersection has finite index in each. A subgroup $H$ is \emph{commensurated} in $G$ if it is commensurable with $gHg^{-1}$ for every $g\in G$.

\begin{lemma}\label{lem:bounded-index}
The inclusion of $H$, with its induced bornology, into $G$ is a coarse equivalence if and only if $H$ has bounded index.
\end{lemma}
\begin{proof}
The inclusion $i:H\hookrightarrow G$ is bornologous. If $G=HD$, choose $r(x)\in H$ and $d_x\in D$ with $x=r(x)d_x$. If $x^{-1}y\in B$, then
\[
r(x)^{-1}r(y)=d_xx^{-1}yd_y^{-1}\in DBD^{-1}.
\]
Thus $r$ is bornologous, and $r(x)^{-1}x\in D$ makes $ri$ and $ir$ close to the respective identities. Conversely, if $r:G\to H$ is a coarse inverse to $i$, closeness of $ir$ to $\mathrm{id}_G$ gives $D\in\B$ with $r(x)^{-1}x\in D$ for all $x\in G$, whence $G=HD$.
\end{proof}

\begin{lemma}\label{lem:quotient}
Let $N\trianglelefteq G$ be bounded, let $q:G\to G/N$ be the quotient map, and equip $G/N$ with the quotient bornology
\[
\overline{\B}\coloneqq\{A\subseteq G/N:A\subseteq q(B)\text{ for some }B\in\B\}.
\]
Then $q:G\to G/N$ is a coarse equivalence.
\end{lemma}
\begin{proof}
The quotient bornology is a group bornology, and $q$ is bornologous. Choose a section $s$. If $u^{-1}v\in q(B)$, then $s(u)^{-1}s(v)\in q^{-1}(q(B))=BN$, so $s$ is bornologous. Also $qs=\mathrm{id}$ and $s(q(g))^{-1}g\in N$, proving coarse equivalence.
\end{proof}

\subsection{Coarsely bounded subsets of topological groups}\label{sec:cb}
Recall that $\CB(G)$ consists of the sets of finite diameter in every continuous left-invariant pseudometric on $G$. This is a group bornology since $d(e,xy)\le d(e,x)+d(e,y)$ and $d(e,x^{-1})=d(e,x)$ for each such $d$. Every compact set is CB. A group is \emph{locally CB} if it has a CB identity neighborhood and \emph{CB-generated} if some CB subset generates it algebraically. A countable union of bounded sets is \emph{$\sigma$-bounded}, or \emph{$\sigma$-CB} for this bornology.

We use two criteria of Rosendal for separable metrizable groups, stated in
\emph{Large scale geometry of automorphism groups}
(\href{https://arxiv.org/abs/1403.3107}{2014, \S1.1, p.~2}).
For Polish groups see also \citet[p.~4 and Theorem~1.1]{Rosendal}.
\begin{enumerate}
\item\label{crit:cb-set} A set $B\subseteq G$ is CB if and only if for every identity neighborhood $V$ there are a finite set $F\subseteq G$ and an integer $k\ge1$ with $B\subseteq(FV)^k$.
\item\label{crit:cb-metric} The group $G$ is locally CB if and only if it admits a compatible left-invariant metric whose bounded sets are precisely the CB sets.
\end{enumerate}
Rosendal's relative property~\textup{(OB)} agrees with coarse boundedness here, since adding a continuous left-invariant pseudometric to a compatible left-invariant metric yields another such metric. For a countable discrete group, taking $V=\{e\}$ in criterion~\textup{(\ref{crit:cb-set})} shows that the CB sets are exactly the finite sets.

\begin{lemma}\label{lem:closure}
Let $G$ be a topological group. In part~(2) assume also that $G$ is a Baire space.
\begin{enumerate}
\item The closure of every CB subset is CB.
\item If $G$ is not locally CB, then $G$ is not a countable union of CB sets.
\end{enumerate}
\end{lemma}
\begin{proof}
(1) A subset and its closure have the same diameter in every continuous pseudometric.

(2) If $G=\bigcup_n B_n$ with each $B_n$ CB, then each $\overline{B_n}$ is CB by (1). The Baire property gives some $\overline{B_n}$ with nonempty interior. Translating this interior to contain $e$ gives a CB identity neighborhood, a contradiction.
\end{proof}

\section{The full Higson corona and the size of its components}\label{sec:one-ended}

\subsection{Slowly oscillating functions and coarse cuts}\label{sec:higson}

For a group bornology $\B$ on $G$, a bounded function $f:G\to\mathbb C$ is \emph{slowly oscillating} if, for every $B\in\B$ and $\varepsilon>0$,
\[
D_{B,\varepsilon}(f)\coloneqq
\{x\in G:|f(xb)-f(x)|\ge\varepsilon\text{ for some }b\in B\}
\]
belongs to $\B$. Let $B_h(G,\B)$ be the unital $C^*$-algebra of bounded slowly oscillating functions, with no continuity or measurability assumption, and put
\[
B_0(G,\B)\coloneqq
\{f\in\ell^\infty(G):\{x:|f(x)|\ge\varepsilon\}\in\B
 \text{ for every }\varepsilon>0\}.
\]
If $f\in B_0(G,\B)$ and $F\coloneqq\{x:|f(x)|\ge\varepsilon/2\}$, then
\[
D_{B,\varepsilon}(f)\subseteq F\cup FB^{-1}\in\B.
\]
Thus $B_0(G,\B)\subseteq B_h(G,\B)$. The condition defining $B_0$ passes to uniform limits and is preserved by multiplication by bounded functions. Hence $B_0$ is a closed ideal. The \emph{full Higson corona} $\nu_\B(G)$ is the compact Hausdorff Gelfand spectrum of the quotient \citep{Roe,DW}, so
\[
C(\nu_\B(G))\cong B_h(G,\B)/B_0(G,\B).
\]
If $G\in\B$, the quotient is zero and the corona is empty. Otherwise it is nonzero and unital, and the corona is a singleton exactly when
\begin{equation}\label{eq:singleton-algebra}
B_h(G,\B)=\mathbb C\cdot1+B_0(G,\B).
\end{equation}
For the intrinsic CB bornology of a topological group, write $\nu_{\mathrm{CB}}(G)\coloneqq\nu_{\CB(G)}(G)$.

Each ultrafilter $\mathcal U$ on $G$ containing the complement of every bounded set defines a character
\[
 p_{\mathcal U}([f])\coloneqq\lim_{\mathcal U}f.
\]
For bounded $f$ the ultralimit exists, respects the algebra operations, and vanishes on $B_0$. Conversely, given a character $p$, consider the sets
\[
 \{x:|f(x)-p([f])|<\varepsilon\},
 \qquad f\in B_h(G,\B),\quad \varepsilon>0.
\]
Every finite intersection is unbounded. Otherwise $v=\sum_i |f_i-p([f_i])|^2$ would be bounded below by some $\delta>0$ off a bounded set. The function $1/\max\{v,\delta\}$ is slowly oscillating by uniform continuity of $t\mapsto1/\max\{t,\delta\}$ on the range of $v$. Its class would invert $[v]$, contradicting $p([v])=0$. Thus these sets and the complements of bounded sets extend to an ultrafilter representing $p$. For metric spaces this is the usual ultrafilter description of the corona \citep[\S1]{BCZ}.

For a compact Hausdorff space $K$ write $\Clop(K)$ for the Boolean algebra of its clopen subsets and $\pi_0(K)$ for its space of connected components with the quotient topology. The following identification relates coarse ends to the binary corona
\citep[\S3]{BP}. For the finitary case see the author's preprint \emph{A coarse-geometric interpretation of Holt's one-end theorem} (\href{https://arxiv.org/abs/2607.25846}{arXiv:2607.25846}).

\begin{proposition}[Coarse ends and corona components]\label{prop:components}
For any group bornology $\B$ on $G$ there are canonical identifications
\[
 \mathfrak E(G)\cong\Clop\bigl(\nu_\B(G)\bigr),\qquad
 \Ends(G)\cong\pi_0\bigl(\nu_\B(G)\bigr).
\]
In particular, $G$ has one coarse end if and only if its full corona is nonempty and connected.
\end{proposition}
\begin{proof}
Put $K=\nu_\B(G)$. The characteristic function $\chi_A$ belongs to $B_h(G,\B)$ exactly when $A$ is a coarse cut. Indeed, for $0<\varepsilon\le1$ we have
\[
 D_{B,\varepsilon}(\chi_A)
   =(AB^{-1}\setminus A)\cup(A^cB^{-1}\setminus A^c).
\]
For a coarse cut $A$, the projection $[\chi_A]\in C(K)$ is the indicator of a clopen set. This assignment preserves Boolean operations, and $[\chi_A]=0$ precisely when $A$ is bounded.

Conversely, represent a clopen indicator in $C(K)$ by a real-valued $u\in B_h(G,\B)$, taking the real part of any representative. Then $u^2-u\in B_0(G,\B)$. For $A=\{x:u(x)>1/2\}$ we have pointwise
\[
 |u-\chi_A|=\min\{|u|,|1-u|\}\le 2|u^2-u|,
\]
because $\max\{|u|,|1-u|\}\ge1/2$. Thus $u-\chi_A\in B_0(G,\B)$, so $\chi_A\in B_h(G,\B)$ and $A$ is a coarse cut. This proves the Boolean isomorphism.

Sending a point to its ultrafilter of clopen neighborhoods now gives a continuous map
\[
 q_\B:K\longrightarrow\Ends(G).
\]
By compactness every ultrafilter of clopen sets has nonempty intersection. Any point of this intersection has the given ultrafilter of clopen neighborhoods, so $q_\B$ is onto. Its fibers are the quasi-components of $K$, which in a compact Hausdorff space coincide with the connected components. The second identification follows since $q_\B$ is a continuous surjection from a compact space onto a Hausdorff space and hence a quotient map.
\end{proof}

\subsection{Local oscillation and the singleton criterion}
A slowly oscillating function need not be continuous, but its values on a dense subset determine its class in the corona algebra.

\begin{lemma}[Local oscillation and restriction to a dense set]\label{lem:dense-determination}
Let $G$ be a metrizable topological group and $f\in B_h(G,\CB(G))$.
\begin{enumerate}
\item For each $\varepsilon>0$ the set
\[
 P_\varepsilon(f)\coloneqq
 \{x\in G:\text{every open }U\ni x\text{ contains }y
                   \text{ with }|f(y)-f(x)|\ge\varepsilon\}
\]
is CB.
\item For every dense $D\subseteq G$,
\[
 f\in B_0(G,\CB(G))
 \quad\Longleftrightarrow\quad
 \{y\in D:|f(y)|\ge\varepsilon\}\in\CB(G)
 \ \text{for every }\varepsilon>0.
\]
In particular, two bounded slowly oscillating functions agreeing on $D$ represent the same class in the corona algebra.
\end{enumerate}
\end{lemma}
\begin{proof}
(1) If $P_\varepsilon(f)$ were not CB, some continuous left-invariant pseudometric $d$ would give it infinite diameter. Choose $x_n\in P_\varepsilon(f)$ with $d(e,x_n)>n$. For a decreasing open neighborhood base $(V_n)$ at $e$, choose $v_n\in V_n$ with $|f(x_nv_n)-f(x_n)|\ge\varepsilon$. Since $v_n\to e$, the set $K=\{e\}\cup\{v_n:n\ge1\}$ is compact and hence CB. But $D_{K,\varepsilon}(f)$ contains every $x_n$, contradicting slow oscillation.

(2) The forward implication follows by restriction. For the converse fix $\varepsilon>0$ and set $F=\{y\in D:|f(y)|\ge\varepsilon/2\}$. We have
\[
 \{x\in G:|f(x)|\ge\varepsilon\}
 \ \subseteq\ P_{\varepsilon/2}(f)\cup\overline F .
\]
Indeed, any $x$ on the left outside $P_{\varepsilon/2}(f)$ has an open neighborhood $U$ with $U\cap D\subseteq F$. Density gives $x\in\overline F$. Both sets on the right are CB by (1) and Lemma~\ref{lem:closure}(1). Apply the equivalence to the difference of two functions for the final assertion.
\end{proof}

If $G$ is not locally CB, every nonempty open set is unbounded. For each fixed $h\in G$ it therefore meets the complement of $D_{\{h\},\varepsilon}(f)$.

\begin{theorem}[Singleton corona without local coarse boundedness]\label{thm:nonlocal-corona}
Let $G$ be a metrizable topological group that is not locally CB, equipped with its intrinsic left coarse structure. Every $f\in B_h(G,\CB(G))$ satisfies
\[
f-c\in B_0(G,\CB(G))\qquad\text{for some }c\in\mathbb C.
\]
Consequently, $\nu_{\mathrm{CB}}(G)$ is a singleton and $|\Ends(G)|=1$.
\end{theorem}
\begin{proof}
Fix $f\in B_h(G,\CB(G))$ and $\varepsilon>0$. Write $P_\varepsilon=P_\varepsilon(f)$ as in Lemma~\ref{lem:dense-determination}. For $x,y\notin P_\varepsilon$, set $h=x^{-1}y$. Choose open neighborhoods $U$ of $x$ and $W$ of $y$ on which $f$ differs from $f(x)$ and $f(y)$, respectively, by less than $\varepsilon$. Since $U\cap Wh^{-1}$ is open and contains $x$, we may choose $z\in U\cap Wh^{-1}$ outside $D_{\{h\},\varepsilon}(f)$. Then
\[
 |f(x)-f(y)|
 \le |f(x)-f(z)|+|f(z)-f(zh)|+|f(zh)-f(y)|<3\varepsilon .
\]

The CB sets $P_{1/n}$ increase with $n$ and have nonempty complements since $G$ is unbounded. As $f$ is bounded, the sets
\[
 K_n\coloneqq\overline{f(G\setminus P_{1/n})}\subseteq\mathbb C
\]
are nonempty, compact and decreasing, with $\diam K_n\le 3/n$. Their intersection is a singleton $\{c\}$. For $\eta>0$ choose $n$ with $3/n<\eta$. Then $\{x:|f(x)-c|\ge\eta\}\subseteq P_{1/n}$, proving $f-c\in B_0(G,\CB(G))$. Equation~\eqref{eq:singleton-algebra} and Proposition~\ref{prop:components} give the two conclusions.
\end{proof}

\begin{genericremark}[Constancy on a comeager set]
Under the hypotheses of Theorem~\ref{thm:nonlocal-corona}, fix $f$ and the corresponding constant $c$. The exceptional set
\[
 G\setminus S=\bigcup_{m\ge1}\{x:|f(x)-c|\ge1/m\},
 \qquad S\coloneqq\{x:f(x)=c\},
\]
is a countable union of CB sets and is meager. Indeed, the closure of each set in the union is CB by Lemma~\ref{lem:closure}(1), so it has empty interior. If $G$ is Baire, $S$ is dense and comeager. If $G$ is both Baire and separable, fix a countable dense subgroup $H$. The set $\bigcap_{h\in H}Sh^{-1}$ is dense and comeager, and $f=c$ on the dense coset $xH$ for each $x$ in this intersection.
\end{genericremark}

\begin{corollary}\label{cor:local-necessary}
If a metrizable topological group has more than one coarse end for its intrinsic CB bornology, then it is locally CB.
\end{corollary}

\subsection{Cardinality, weight, and nonempty \texorpdfstring{$G_\delta$}{G-delta} sets}
Write $w(K)$ for the least cardinality of a base of $K$ and $\Nstar=\beta\mathbb N\setminus\mathbb N$, with $\mathbb N$ discrete. A $G_\delta$ point is a point whose singleton is a countable intersection of open sets. For the intrinsic bornology write $q_G$ for the component map $q_{\CB(G)}$ of Proposition~\ref{prop:components}.

In the full corona of an unbounded metric space, every nonempty
$G_\delta$ set has nonempty interior and every nonempty open set contains
a copy of $\Nstar$ \citep[Theorem~1(i), (ii)]{Protasov2011}. Such a copy
is closed by compactness. In the separable
case, part~(iv) of the same theorem gives weight $\mathfrak c$ on passing
to a countable dense subspace, which is coarsely dense and has the same
corona. Neither properness nor an ultrametric is required. The radial
interpolation argument below will also apply to individual components in
Section~\ref{sec:all-components}.

\begin{theorem}[Cardinality trichotomy]\label{thm:corona-trichotomy}
Let $G$ be a separable metrizable group with its intrinsic left coarse structure. Then
\[
 |\nu_{\mathrm{CB}}(G)|=
 \begin{cases}
  0 & \text{if $G$ is CB},\\
  1 & \text{if $G$ is not locally CB},\\
  2^{\mathfrak c} & \text{if $G$ is locally CB and unbounded}.
 \end{cases}
\]
The full intrinsic corona is metrizable precisely when it is empty or a singleton.

If $G$ is locally CB and unbounded, the corona has weight $\mathfrak c$ and every nonempty $G_\delta$ subset contains a closed copy of $\Nstar$. For every $G_\delta$ point $\xi$ of $\Ends(G)$, the fiber $q_G^{-1}(\xi)$ therefore contains such a copy and has weight $\mathfrak c$ and cardinality $2^{\mathfrak c}$. This applies to all components if $\Ends(G)$ is metrizable.
\end{theorem}
\begin{proof}
The definition gives the first case and Theorem~\ref{thm:nonlocal-corona} gives the second. Suppose $G$ is locally CB and unbounded. By criterion~\textup{(\ref{crit:cb-metric})} in Section~\ref{sec:cb}, there is a compatible left-invariant metric $d$ whose bounded sets coincide with the CB sets. Put
\[
 K\coloneqq\nu_{\mathrm{CB}}(G),\qquad
 C(K)\cong B_h(G,\CB(G))/B_0(G,\CB(G)).
\]

The integer-radius entourages form a well-ordered cofinal base, so the
cardinality formula for unbounded ordinal balleans applies
\citep[Theorem~4.2]{PS}. It gives $|K|=2^{2^\kappa}$, where $\kappa$ is
the least cardinality of a set whose fixed-radius neighborhood covers $G$.
A countable dense set has this property and no finite set does, so
$\kappa=\aleph_0$. We also obtain the cardinality directly below.

\emph{Interpolation on a sparse sequence.}
Let $(x_n)$ be any sequence in $G$ whose radii $r_n=d(e,x_n)$ satisfy $r_1>0$ and $r_{n+1}-r_n\ge n$. The sequence eventually leaves every CB set, so restriction induces a unital $*$-homomorphism
\[
 C(K)\longrightarrow \ell^\infty(\mathbb N)/c_0(\mathbb N)
 \cong C(\mathbb N^*),\qquad
 [f]\longmapsto [(f(x_n))_{n\ge1}].
\]
To prove surjectivity, take $a=(a_n)\in\ell^\infty(\mathbb N)$ and interpolate linearly between the values $\varphi(r_n)=a_n$, setting $\varphi=a_1$ on $[0,r_1]$. Then $\varphi$ is bounded and is $2\|a\|_\infty/N$-Lipschitz on $[r_N,\infty)$. Put $f(x)\coloneqq\varphi(d(e,x))$. For a nonempty CB set $B$, let $R\coloneqq\sup_{b\in B}d(e,b)$. If $d(e,x)>r_N+R$, then $d(e,xb)>r_N$ for all $b\in B$, and
\[
 |f(xb)-f(x)|
 \le \frac{2\|a\|_\infty}{N}\,d(x,xb)
 \le \frac{2\|a\|_\infty R}{N}.
\]
For each $\varepsilon>0$, choosing $N$ so that the last bound is less than $\varepsilon$ shows that $D_{B,\varepsilon}(f)$ is bounded. Thus $f$ is slowly oscillating and $f(x_n)=a_n$. More generally, any bounded $\varphi$ whose Lipschitz constants on tails tend to zero gives a slowly oscillating radial function. By Gelfand duality the surjection induces a closed embedding $j:\Nstar\hookrightarrow K$, with $j(p)([f])=\lim_{n\to p}f(x_n)$ for every free ultrafilter $p$ on $\mathbb N$. In particular, if $v\in B_h(G,\CB(G))$ represents $u\in C(K)$ and $v(x_n)\to0$, then $u\circ j=0$.

\emph{A copy of $\Nstar$ in a prescribed $G_\delta$ set.}
Let $W=\bigcap_{n\ge1}O_n$ be nonempty, with each $O_n$ open in $K$. Fix $p\in W$. By Urysohn's lemma choose continuous $u_n:K\to[0,1]$ with $u_n(p)=0$ and $u_n=1$ off $O_n$. The uniformly convergent sum $u=\sum_{n\ge1}2^{-n}u_n$ satisfies
\[
 p\in Z(u)\coloneqq u^{-1}(\{0\})\subseteq W.
\]
Choose $v\in B_h(G,\CB(G))$ representing $u$. For each $n$, the set $A_n=\{x:|v(x)|<1/n\}$ is unbounded. Indeed, if $A_n$ were bounded, the function
\[
 b(x)=\frac{\overline{v(x)}}{\max\{|v(x)|^2,n^{-2}\}}
\]
would satisfy $bv=1$ off $A_n$. The scalar function defining $b$ is bounded and uniformly continuous on the closed disk of radius $\|v\|_\infty$, so $b$ is bounded and slowly oscillating. Thus $[b]u=1$ in $C(K)$, contradicting $u(p)=0$.

Now choose $x_n\in A_n$ inductively with the radial gaps required above. Since $v(x_n)\to0$, the resulting embedding satisfies $j(\Nstar)\subseteq Z(u)\subseteq W$.

\emph{Cardinality and weight.}
Choose a countable dense set $D\subseteq G$. By Lemma~\ref{lem:dense-determination}(2), the surjection $f|_D\mapsto[f]$ from the restrictions of bounded slowly oscillating functions onto $C(K)$ is well defined. Hence $|C(K)|\le|\mathbb C^D|=\mathfrak c$. Since continuous functions separate points, evaluation embeds $K$ in $\mathbb C^{C(K)}$. Thus $w(K)\le\mathfrak c$ and $|K|\le2^{\mathfrak c}$.

For the lower bounds we use $|\Nstar|=2^{\mathfrak c}$ and $w(\Nstar)=\mathfrak c$. Both facts also follow from the cited metric results applied to $\mathbb N$ with $d(m,n)=\max\{m,n\}$ for $m\ne n$. At each fixed radius, all but finitely many balls are singletons, so every bounded function is slowly oscillating and the corona is $\Nstar$.

Taking $W=K$ gives the lower bounds for $K$. If $\xi$ is a $G_\delta$ point of $\Ends(G)$, its fiber $W=q_G^{-1}(\xi)$ is a nonempty $G_\delta$ in $K$. The same lower bounds apply to $W$, and the upper bounds follow by inclusion. Every point of a metrizable space is a $G_\delta$ point, and every compact metrizable space has countable weight.
\end{proof}

For proper metrics, related results include the bound on the character of
a point \citep[Theorem~1.2]{BCZ} and the closure theorem
\citep[Theorem~1]{Keesling}.

\subsection{The size of every component}\label{sec:all-components}
The space $\Nstar$ itself contains a closed copy of $\beta\mathbb N$. Partition $\mathbb N$ into infinite blocks indexed by $\mathbb N$ and choose a free ultrafilter on each block. The resulting map $\mathbb N\to\Nstar$ extends continuously to $\beta\mathbb N$. The Stone extension of the map sending each integer to the index of its block is a left inverse, so the extension is an embedding.

To find such a copy in the fiber over an arbitrary end, we must account for all its coarse cuts. The preceding $G_\delta$ argument handles only countably many conditions. An unbounded subgroup generated by a CB set lets us treat all the cuts at once.

\begin{theorem}[Component dichotomy]\label{thm:component-dichotomy}
Let $G$ be a locally CB, unbounded, separable metrizable group. Exactly one of the following alternatives holds.
\begin{enumerate}
\item Every CB subset of $G$ generates a CB subgroup, so $G$ is coarsely locally elliptic. Its corona $\nu_{\mathrm{CB}}(G)$ is zero-dimensional and $q_G$ is a homeomorphism.
\item Some CB subset of $G$ generates an unbounded subgroup. For every $\xi\in\Ends(G)$ the component $q_G^{-1}(\xi)$ contains a closed copy of $\beta\mathbb N$. Each component has weight $\mathfrak c$ and cardinality $2^{\mathfrak c}$.
\end{enumerate}
\end{theorem}
\begin{proof}
Take a compatible left-invariant metric $d$ whose bounded sets are the CB sets. Write $K=\nu_{\mathrm{CB}}(G)$ and $r(x)=d(e,x)$.

For (1), the points reachable from $x$ by finite chains of steps of length at most $\varepsilon$ form the coset $x\langle\overline B_d(e,\varepsilon)\rangle$. At each fixed $\varepsilon$ these cosets have uniformly bounded diameter by coarse local ellipticity and left invariance. The zero-dimensionality criterion for metric coronas now gives $\dim K=0$
\citep[Theorem~3.1]{BCZ}. Its components are singletons, so Proposition~\ref{prop:components} gives the homeomorphism.

For (2), fix a symmetric CB set $B$ such that $H=\langle B\rangle$ is unbounded. Choose $R>\sup_{b\in B}r(b)$. A step from $x$ to $xb$ with $b\in B$ changes $r$ by less than $R$.

\emph{Intersections with shells.}
For each unbounded coarse cut $U$ there exists $t_U$ such that
\[
 U\cap S_t\ne\varnothing\qquad(t\ge t_U),\qquad
 S_t\coloneqq\{x\in G:t\le r(x)\le t+R\}.
\]
If $xH\subseteq U$ for some $x$, choose $t>r(x)$ and follow a finite path of $B$-steps in $xH$ from $x$ to a vertex of radius greater than $t$. The first vertex of radius at least $t$ belongs to $U\cap S_t$.

Otherwise every coset of $H$ meets $U^c$. Take $t$ larger than all radii in the bounded set $UB\setminus U$. Start at a point of $U$ of radius greater than $t+R$ and follow a path of $B$-steps to $U^c$, stopping at the first exit. The final vertex belongs to $UB\setminus U$ and has radius below $t$. The vertex immediately preceding the first drop below $t$ is still in $U$ and belongs to $S_t$. This proves the claim.

\emph{Points in the fiber over a prescribed end.}
Set $t_n=(R+1)n^2$ for $n\ge1$ and partition the positive integers into infinite sets $I_1,I_2,\ldots$. Put
\[
 X_j\coloneqq\bigcup_{n\in I_j}S_{t_n}.
\]
Fix $\xi\in\Ends(G)$. Each finite intersection of coarse cuts $U$ with $[U]\in\xi$ is an unbounded coarse cut. It therefore meets each $X_j$ in an unbounded set, even though the threshold may depend on the intersection. For each $j$ we can thus choose an ultrafilter $\mathcal U_j$ containing $X_j$, all such $U$, and all complements of CB sets. Its character $p_j=p_{\mathcal U_j}$ satisfies
\[
 p_j([\chi_U])=1\quad\Longleftrightarrow\quad [U]\in\xi
 \qquad(U\in\CC(G)),
\]
because $\xi$ chooses exactly one of $[U]$ and $[U^c]$. Thus $q_G(p_j)=\xi$.

\emph{Interpolation in the fiber.}
For $a=(a_j)\in\ell^\infty(\mathbb N)$ set $\varphi=a_j$ on $[t_n,t_n+R]$ whenever $n\in I_j$. Extend $\varphi$ constantly to the left of $t_1$ and linearly across the gaps. Since $t_{n+1}-t_n-R\to\infty$, the radial estimate in the proof of Theorem~\ref{thm:corona-trichotomy} shows that $f=\varphi\circ r$ is slowly oscillating. As $f=a_j$ on $X_j$, we have $p_j([f])=a_j$. Evaluation therefore gives a surjective unital $*$-homomorphism
\[
 C(K)\longrightarrow\ell^\infty(\mathbb N)=C(\beta\mathbb N),
 \qquad u\longmapsto (u(p_j))_{j\ge1}.
\]
Its dual embeds $\beta\mathbb N$ onto the closure of $\{p_j:j\ge1\}$, which lies in the closed fiber $q_G^{-1}(\xi)$. The closed subspace $\Nstar$ gives the lower bounds on weight and cardinality. Theorem~\ref{thm:corona-trichotomy} gives the matching upper bounds.
\end{proof}

In the standard Cayley graph of $\mathbb Z^2$, the complement of each finite square box is connected. Thus $\mathbb Z^2$ has one coarse end, and its full corona is connected and contains a closed copy of $\beta\mathbb N$.

\needspace{6\baselineskip}
\begin{example*}[Components over non-$G_\delta$ ends]
Let $G=F(a_1,a_2,\ldots)$ be the discrete free group of countably
infinite rank. We use the right-translation version of the construction
in \citet[Proposition~5.1]{Cornulier}. For $J\subseteq\mathbb N$ let
$A_J$ consist of all reduced words beginning with $a_j^{\pm1}$ for
some $j\in J$. Right multiplication by a word $w$ can change membership
only at inverses of prefixes of $w$, including the empty prefix. Thus
$A_J$ is a coarse cut.

The map $J\mapsto[A_J]$ embeds $\mathcal P(\mathbb N)$ in $\mathfrak E(G)$. Indeed $A_{\mathbb N}$ omits just the identity and every nonempty $J$ yields an infinite set. Stone duality gives a surjection
\[
 \pi:\Ends(G)\longrightarrow\beta\mathbb N,\qquad
 \pi(\xi)=\{J\subseteq\mathbb N:[A_J]\in\xi\}.
\]
Fix a free ultrafilter $p$ and $\xi\in\pi^{-1}(p)$. If $q_G^{-1}(\xi)$
contained a nonempty $G_\delta$ subset of the ambient corona, the proof
of Theorem~\ref{thm:corona-trichotomy} would give a sequence $(x_n)$
escaping every finite set, with all free ultrafilter limits in this
fiber. Discard the finitely many occurrences of the identity, if any,
and let $j_n$ be the index of the first letter of $x_n$.

There exists $J\notin p$ with $j_n\in J$ infinitely often. Take a singleton if an index recurs infinitely often. Otherwise split the range into two infinite parts and take one outside $p$. A free ultrafilter on $\mathbb N$ containing $\{n:j_n\in J\}$ now gives a character taking value $1$ on $[\chi_{A_J}]$. This forces $[A_J]\in\xi$, contrary to $J\notin p$.

In particular $\xi$ is not a $G_\delta$ point, since $q_G$ is continuous and onto. Surjectivity of $\pi$ gives at least $|\Nstar|=2^{\mathfrak c}$ such ends, and Theorem~\ref{thm:corona-trichotomy} supplies the matching upper bound. Since $\langle a_1\rangle$ is unbounded, Theorem~\ref{thm:component-dichotomy} gives a closed copy of $\beta\mathbb N$ in each of the corresponding components.
\end{example*}

\needspace{5\baselineskip}
\begin{remark}[Continuous slowly oscillating functions]\label{rem:continuous-corona}
For the precompact bornology, the absence of a precompact identity
neighborhood forces every bounded continuous slowly oscillating
function to be constant \citep[Proposition~4.3(ii)]{HP}. Theorem~\ref{thm:nonlocal-corona}
gives the same conclusion for continuous $f\in B_h(G,\CB(G))$ under its
hypotheses. Indeed, for the constant $c$ in that theorem, each open set
$\{x:|f(x)-c|>\varepsilon\}$ is CB and hence empty. Without continuity
we obtain constancy modulo $B_0$.
\end{remark}

\subsection{Mapping class groups of infinite graphs and surfaces}\label{sec:mcg-applications}

Let $\Gamma$ be a connected locally finite graph and $\Sigma$ a connected orientable infinite-type surface without boundary. Denote their topological end spaces by $E(\Gamma)$ and $E(\Sigma)$. The Polish group $\PMap(\Gamma)$ consists of proper homotopy classes of proper homotopy equivalences fixing $E(\Gamma)$ pointwise \citep[Section~2.3]{DHK}. Write $E_\ell(\Gamma)$ for the ends accumulated by loops and $\Gamma_c$ for the smallest core subgraph containing all immersed loops. Give the orientation-preserving mapping class group $\Map(\Sigma)$ its usual Polish topology. Let $\PMap(\Sigma)$ be the closed subgroup of all classes fixing $E(\Sigma)$ pointwise. Each group carries its own intrinsic CB bornology. The \emph{Loch Ness monster surface} is the one-ended orientable surface of infinite genus without boundary.

For the full mapping class group we use the local coarse boundedness
criterion of \citet[Theorem~1.4, corrected author version]{MR}.

\begin{corollary}[Singleton coronas of big mapping class groups]\label{cor:mcg-singleton}
\leavevmode
\begin{enumerate}
\item If $\Gamma$ has infinite rank, then $\nu_{\mathrm{CB}}(\PMap(\Gamma))$ is a singleton if and only if either $E_\ell(\Gamma)$ is infinite or infinitely many components of $\Gamma\setminus\Gamma_c$ have infinite end spaces.
\item The corona $\nu_{\mathrm{CB}}(\PMap(\Sigma))$ is a singleton if and only if either $E(\Sigma)$ is infinite or $\Sigma$ is a Loch Ness monster surface with a positive finite number of punctures.
\item The corona $\nu_{\mathrm{CB}}(\Map(\Sigma))$ is a singleton if and
only if $\Sigma$ fails the Mann--Rafi criterion.
\end{enumerate}
Whenever the stated condition holds, the group has exactly one intrinsic coarse end.
\end{corollary}
\begin{proof}
By Theorem~\ref{thm:corona-trichotomy}, the corona is a singleton precisely
when the group is not locally CB. For (1) apply the classification for pure
mapping class groups of graphs \citep[Theorem~D]{DHK}. For (2) use the
corresponding classification for surfaces \citep[Theorem~1.1(b)]{Hill}.
Part~(3) follows from the criterion recalled above. In each
case Theorem~\ref{thm:nonlocal-corona} gives one-endedness.
\end{proof}

\begin{example}[Graphs and surfaces]\label{ex:mcg-concrete}
(a) Attach a circle to every vertex of an infinite rooted binary tree to obtain $\Gamma_1$. Then $E_\ell(\Gamma_1)=E(\Gamma_1)$ is a Cantor space. To obtain $\Gamma_2$, attach a circle at each vertex of a ray and join each vertex by an edge to the root of a separate infinite binary tree. Only one end of $\Gamma_2$ is accumulated by loops, but removing the core leaves infinitely many binary trees. Corollary~\ref{cor:mcg-singleton}(1) gives
\[
|\nu_{\mathrm{CB}}(\PMap(\Gamma_i))|
 =|\Ends(\PMap(\Gamma_i))|=1
 \qquad(i=1,2).
\]

(b) Corollary~\ref{cor:mcg-singleton}(2) applies to the Cantor-tree surface $S^2\setminus C$ for a Cantor set $C$, the blooming Cantor-tree surface, and the Loch Ness monster surface with a positive finite number of punctures. Their pure mapping class groups have singleton intrinsic coronas and one coarse end. The pure mapping class group of the unpunctured Loch Ness monster surface is CB \citep[Theorem~1.1(a)]{Hill}, so its intrinsic corona and coarse end space are empty.

(c) On the first surface in \citet[Example~6.13, corrected author version]{MR},
stable neighborhoods of pairwise incomparable end types accumulate at
a further end. The full mapping class group is not locally CB, so
Corollary~\ref{cor:mcg-singleton}(3) gives a singleton intrinsic corona
and one coarse end.

(d) Let $\Sigma$ be a stable avenue surface. Its group $G=\Map(\Sigma)$ is unbounded and CB generated. Oh, Qing, and Wu prove that $G$ is one-ended in their preprint \href{https://web.math.utk.edu/~yqing/OQW.pdf}{\emph{The number of ends of big mapping class groups}} (May 2026, Definitions~2.6--2.7 and Theorems~4.16 and~5.9). The two theorems treat surfaces with and without an end of discrete type, respectively. The earlier version (\href{https://arxiv.org/abs/2512.09776v2}{arXiv:2512.09776v2}) treats only the first case.

Choose a symmetric CB generating set whose powers are cofinal, as in Proposition~\ref{prop:polish-generation}. A nontrivial coarse cut would have two unbounded sides with bounded vertex boundaries. By the density assertion of Proposition~\ref{prop:metric-comparison},
each side would contain a tail of a metrically transient ray. Outside a ball containing both boundaries, the tails would lie in distinct unbounded components, contradicting one-endedness of the Cayley graph. Thus $G$ has one coarse end. Since $G$ is locally CB and generated by a CB set, Proposition~\ref{prop:components} and Theorem~\ref{thm:component-dichotomy} give a connected full corona of cardinality $2^{\mathfrak c}$ containing a closed copy of $\beta\mathbb N$.
\end{example}

\subsection{Products and direct sums of discrete groups}
The one-end theorems of \citet{Holt} and \citet[Theorem~1.26]{Cornulier}
use local finiteness and regional ellipticity, respectively. Theorem~\ref{thm:nonlocal-corona}
requires neither a CB generating set nor coarse local ellipticity.

\begin{example}[Countable products of discrete groups]\label{ex:discrete-products}
Let $(\Gamma_n)_{n\ge1}$ be countable discrete groups, infinitely many of them infinite. Give $G=\prod_{n\ge1}\Gamma_n$ the product topology, so $G$ is Polish. A subset $D$ is CB precisely when each $\pi_n(D)$ is finite. Indeed, pulling back continuous left-invariant pseudometrics along $\pi_n$ shows that the image of a CB set is CB, hence finite in a countable discrete group. Conversely, if each projection is finite, $D$ lies in the compact product $\prod_n\pi_n(D)$.

Every basic identity neighborhood leaves an infinite factor unrestricted, so $G$ is not locally CB. Consequently,
\[
|\nu_{\mathrm{CB}}(G)|=|\Ends(G)|=1.
\]
If all factors are the free group $F_2$ or all are $\mathbb Z$, any element with an infinite-order coordinate generates an unbounded subgroup, so $G$ is not coarsely locally elliptic. Locally finite factors such as the finitary symmetric group $\Sym_{\mathrm{fin}}(\mathbb N)$ or $\bigoplus_{m\ge1}S_3$ give nonabelian coarsely locally elliptic examples, since $\pi_n(\langle D\rangle)=\langle\pi_n(D)\rangle$ is finite for every CB set $D$.

For a non-Baire example, give $\bigoplus_{n\ge1}\mathbb Z$ the subspace topology from $\mathbb Z^{\mathbb N}$. Every basic neighborhood of zero projects onto $\mathbb Z$ in some coordinate and hence is unbounded. This countable nondiscrete metrizable group is meager in itself and has a singleton corona by Theorem~\ref{thm:nonlocal-corona}.
\end{example}

\begin{example}[A locally CB group with infinitely many ends]\label{ex:discrete-counterexample}
The countable discrete group $L\coloneqq\bigoplus_{n\ge1}\mathbb Z/2\mathbb Z$ is locally CB and coarsely locally elliptic, but has infinitely many coarse ends. Let $L_n$ be the subgroup supported on the first $n$ coordinates, with $L_0\coloneqq\{e\}$. For every $J\subseteq\mathbb N$, the set
\[
A_J\coloneqq\bigcup_{n\in J}(L_n\setminus L_{n-1})
\]
is a coarse cut because for every finite $B\subseteq L$ there is an $N$ with $B\subseteq L_N$, and right translation by any $b\in B$ preserves each $L_n\setminus L_{n-1}$ with $n>N$. Partitioning $\mathbb N$ into arbitrarily many infinite sets gives arbitrarily many disjoint unbounded coarse cuts. In fact, Theorems~\ref{thm:corona-trichotomy} and~\ref{thm:component-dichotomy} give
\[
 \nu_{\mathrm{CB}}(L)\cong\Ends(L),\qquad
 |\Ends(L)|=2^{\mathfrak c}.
\]
Every component is a singleton, so no end can be a $G_\delta$ point by Theorem~\ref{thm:corona-trichotomy}.
\end{example}

\subsection{A subgroup criterion for arbitrary group bornologies}
If a slowly oscillating function is constant on two left cosets of $H$, an unbounded intersection of $H$ with a suitable conjugate forces the constants to agree. We use the sets $D_{B,\varepsilon}(f)$ from Section~\ref{sec:higson}. Related arguments for the finitary bornology appear in
\citet[\S10]{Cornulier} and \citet[Lemma~7.1 and Proposition~7.5]{Eastridge}.
The abelian case is discussed after Corollary~\ref{thm:abelian}.

\needspace{7\baselineskip}
\begin{theorem}[Unbounded intersections of conjugates]\label{thm:conjugate-intersections}
Let $G$ have a group bornology $\B$ and suppose $G$ is not $\sigma$-bounded. If a $\sigma$-bounded subgroup $H\le G$ satisfies
\[
 H\cap gHg^{-1}\notin\B\qquad\text{for every }g\in G,
\]
then $B_h(G,\B)=\mathbb C\cdot1+B_0(G,\B)$. Consequently, $\nu_\B(G)$ is a singleton and $|\Ends(G)|=1$.
\end{theorem}
\begin{proof}
Write $H=\bigcup_{j\ge1}B_j$ with $B_j\in\B$. For $f\in B_h(G,\B)$ the set
\[
 E\coloneqq\{x\in G:f(xh)\ne f(x)\text{ for some }h\in H\}
   =\bigcup_{j,m\ge1}D_{B_j,1/m}(f)
\]
is $\sigma$-bounded. In particular $G\setminus E$ is nonempty. For $x,y\notin E$, the function $f$ is constant on $xH$ and on $yH$. Set $g=x^{-1}y$. Right multiplication by $g$ sends the unbounded set $x(H\cap gHg^{-1})$ into $yH$. If $\varepsilon=|f(x)-f(y)|$ were positive, then
\[
 x(H\cap gHg^{-1})\subseteq D_{\{g\},\varepsilon}(f),
\]
contradicting slow oscillation. Hence $f=c$ off $E$ for some $c\in\mathbb C$.

Since $E^{-1}E$ is a countable union of products of bounded sets, choose $s\notin E^{-1}E$. Then $Es\cap E=\varnothing$. For every $\varepsilon>0$ we obtain
\[
 \{x:|f(x)-c|\ge\varepsilon\}\subseteq D_{\{s\},\varepsilon}(f)\in\B.
\]
This gives $f-c\in B_0(G,\B)$. The remaining conclusions follow from \eqref{eq:singleton-algebra} and Proposition~\ref{prop:components}.
\end{proof}

\begin{corollary}[Commensurated subgroups and the abelian case]\label{thm:abelian}
Suppose $G$ is not $\sigma$-bounded. If it contains an unbounded $\sigma$-bounded commensurated subgroup, then its full corona is a singleton. In particular, the conclusion holds if $G$ contains an unbounded $\sigma$-bounded normal subgroup or if $G$ is abelian and contains a countable unbounded subset.
\end{corollary}
\begin{proof}
A finite-index subgroup of an unbounded subgroup is unbounded, since finitely many translates of a bounded set have bounded union. Thus commensuration gives the intersection condition in Theorem~\ref{thm:conjugate-intersections}. In the abelian case the subgroup generated by a countable unbounded subset is countable, unbounded and normal.
\end{proof}

For the finitary bornology, Corollary~\ref{thm:abelian} recovers the
singleton theorem for uncountable abelian groups \citep[Proposition~4]{Protasov2005}.
This includes $\bigoplus_{i\in I}\mathbb Z$ for every uncountable $I$.
The one-endedness conclusion includes the theorem of \citet{ScottSonneborn}.
In this setting the subgroup in Theorem~\ref{thm:conjugate-intersections} is countable and \emph{$s$-normal}, meaning that it has infinite intersection with every conjugate \citep[\S5.1]{PT}. The transporter criterion in the author's preprint \emph{Singleton Higson coronas of uncountable groups} (\href{https://arxiv.org/abs/2611.35865}{arXiv:2611.35865}, Theorem~3.1) requires that for every countable $S\subseteq G$ there exist a countable set $D$ such that $g^{-1}Sg\subseteq D$ for uncountably many $g$. Here one fixed subgroup $H$ must meet every conjugate in an unbounded set.

\begin{example}[An $s$-normal subgroup that is not commensurated]\label{ex:s-normal}
Let $G=\Sym_{\mathrm{fin}}(I)$ be the group of permutations of an uncountable set $I$ with finite support, equipped with the finitary bornology. Fix a countably infinite subset $J\subset I$ and let $H=\Sym_{\mathrm{fin}}(J)$ act trivially off $J$. Then $H$ is countable and
\[
 H\cap gHg^{-1}=\Sym_{\mathrm{fin}}(J\cap gJ)
\]
is infinite for every $g\in G$, since $J\setminus gJ$ is finite. Theorem~\ref{thm:conjugate-intersections} gives a singleton corona. For $g$ a transposition exchanging a point $j\in J$ with a point outside $J$, the intersection is the stabilizer of $j$ in $H$. It has infinite index because the $H$-orbit of $j$ is $J$. Thus $H$ is $s$-normal but not commensurated.
\end{example}

\begin{example}[A nonseparable locally CB group with singleton corona]\label{ex:nonseparable}
Give $G=\bigoplus_{i\in I}\mathbb Z/2\mathbb Z$ the discrete topology, with $I$ uncountable. Its CB sets are precisely the finite sets. Indeed, for infinite $A\subseteq G$ the union of the supports of its elements is infinite. Choose distinct coordinates $i_n$ in that union and give them weights $w_{i_n}=n$, assigning weight one to every other coordinate. The continuous invariant metric
\[
 d(x,y)=\sum_{i:\,x_i\ne y_i}w_i
\]
is finite on $G\times G$ and unbounded on $A$, since for each $n$ some $x\in A$ satisfies $d(0,x)\ge n$. Thus $G$ is locally CB, unbounded, and metrizable. Since $G$ is uncountable and every countably infinite subset is unbounded, Corollary~\ref{thm:abelian} gives a singleton corona. This shows why the trichotomy requires separability.
\end{example}

\section{Word metrics, metric ends, and two-ended groups}\label{sec:classification}

We now consider group bornologies in which the bounded sets are precisely the sets of finite diameter for a word metric.

\begin{definition}
A group $G$ with bornology $\B$ is \emph{coarsely geodesic} if some symmetric generating set $K\in\B$ contains $e$ and has powers cofinal in $\B$, meaning that
\[
\B=\{B\subseteq G:B\subseteq K^n\text{ for some }n\ge0\}.
\]
\end{definition}

For such a $K$, define the word length and word metric by
\[
|g|_K\coloneqq\min\{n\ge0:g\in K^n\},\qquad d_K(x,y)\coloneqq|x^{-1}y|_K.
\]
The metric $d_K$ induces the given left coarse structure. Let $X$ be the Cayley graph on $G$ in which distinct vertices $x,y$ are adjacent if $x^{-1}y\in K$. The graph is connected and vertex-transitive, but need not be locally finite. In this section connectedness refers to $X$. Its closed balls of integer radius $r\ge0$ are $B_X(x,r)=xK^r$.

The next lemma restates the criterion for binary slowly oscillating
functions on graphs \citep[\S4, Lemma~4]{ProtasovBinary} in terms of
their supports.

\begin{lemma}\label{lem:one-boundary}
A subset $U\subseteq G$ is a coarse cut if and only if $\partial U\coloneqq UK\setminus U$ is bounded. Every union of components of $X\setminus D$, for bounded $D$, is a coarse cut.
\end{lemma}
\begin{proof}
A path of length at most $n$ from $U$ to $U^c$ first leaves $U$ at a vertex of $\partial U$. Hence
\[
UK^n\setminus U\subseteq(UK\setminus U)K^{n-1}\qquad(n\ge1).
\]
Since the powers of $K$ are cofinal, boundedness of $\partial U$ suffices. Necessity follows by taking $B=K$ in the definition of a coarse cut. Every edge leaving a union of components of $X\setminus D$ ends in $D$, which proves the second assertion.
\end{proof}

\subsection{Comparison with metric ends}
A ray in $X$ is \emph{metrically transient} if it meets each bounded
vertex set in only finitely many vertices. Two such rays determine the
same \emph{metric end} if their tails lie in the same component of
$X\setminus D$ for every bounded vertex set $D$ \citep{KM}. For each component $C$ of $X\setminus D$, let $\Omega(C)$ consist of the metric ends represented by rays with tails in $C$. These sets form a base for the metric end space $\Omega_m(X)$.

\begin{proposition}[Metric ends as a dense subspace]\label{prop:metric-comparison}
Let $X$ be the Cayley graph of an unbounded coarsely geodesic group $G$. Eventual membership in coarse cuts defines a topological embedding
\[
 \iota:\Omega_m(X)\longrightarrow\Ends(G)
\]
with dense image consisting of $G_\delta$ points of $\Ends(G)$. If either end space is finite, $\iota$ is a homeomorphism.
\end{proposition}
\begin{proof}
For a coarse cut $U$, every edge crossing from $U$ to $U^c$ ends in $\partial U$. A metrically transient ray therefore changes sides only finitely often. Equivalent rays have tails in the same component of $X\setminus\partial U$, hence on the same side. Eventual membership is unchanged by bounded modifications and defines a Boolean homomorphism $\mathfrak E(G)\to\{0,1\}$.

Let $\widehat U$ be the clopen set of ends containing $[U]$. Its preimage is the union of $\Omega(C)$ over the components $C$ of $X\setminus\partial U$ contained in $U$, so $\iota$ is continuous. Conversely, each component $C$ of the complement of a bounded set is a coarse cut by Lemma~\ref{lem:one-boundary}, and $\Omega(C)=\iota^{-1}(\widehat C)$. These sets separate metric ends and give the subspace topology on the image.

For $\omega\in\Omega_m(X)$ let $C_n$ be the component of $X\setminus K^n$ containing a tail of a ray representing $\omega$. Then
\[
 \{\iota(\omega)\}=\bigcap_{n\ge1}\widehat{C_n}.
\]
Indeed, for each coarse cut $U$ choose $n$ with $\partial U\subseteq K^n$. Since $C_n$ lies entirely in $U$ or $U^c$, every end containing $[C_n]$ agrees with $\iota(\omega)$ on $[U]$.

For density, let $\widehat U$ be nonempty. Then $U$ is unbounded
and has bounded vertex boundary. Thus $U$ is a metric cut, and vertex
transitivity ensures that it contains a metrically transient ray
\citep[Definition~2.11 and Corollary~3.14]{KM}. The image of the
corresponding metric end belongs to $\widehat U$. If either space is
finite, the image is finite and closed, hence all of $\Ends(G)$.
\end{proof}

\subsection{Connected representatives and translates of a bounded set}

\begin{lemma}[Connected representative of an atom]\label{lem:atom}
Let $G$ be coarsely geodesic, and let $[U]$ be an atom of $\mathfrak E(G)$ with $U^c$ unbounded. There is a coarse cut $C$ with $[C]=[U]$ such that both $C$ and $C^c$ are connected and unbounded.
\end{lemma}
\begin{proof}
Choose a ball $D\coloneqq K^r$ containing $\partial U$. Since
$[U]\ne0$, the clopen set $\widehat U$ is nonempty. By
Proposition~\ref{prop:metric-comparison}, some metric end maps into
$\widehat U$. A ray representing it has a tail in $U$ that avoids $D$
and lies in a component $C$ of $X\setminus D$. Since $\partial U\subseteq D$, no edge of $X\setminus D$ crosses between $U$ and $U^c$, so $C\subseteq U$. This component is unbounded and is a coarse cut by Lemma~\ref{lem:one-boundary}. Thus $0\ne[C]\le[U]$, so atomicity gives $[C]=[U]$. The complement $C^c$ consists of the connected ball $D$ and the other components of $X\setminus D$, each adjacent to $D$, so it is connected. It is unbounded because it contains $U^c$.
\end{proof}

In the proof of their Theorem~4.2, \citet{KM} partition a two-ended
graph into translates of a bounded set. We use the same argument when
the stabilizer of a cut class is unbounded (see also their Corollary~3.6).
Numbering the translates gives a $1$-Lipschitz function that bounds word
length from below on the resulting cyclic subgroup.

\needspace{10\baselineskip}
\begin{lemma}[Partition into translates of a bounded set]\label{lem:translation}
Let $G$ be coarsely geodesic, and let $U$ be a nontrivial coarse cut such that $U$ and $U^c$ are connected. If
\[
H_U\coloneqq\{h\in G:hU\symdiff U\in\B\}
\]
is unbounded, then there are $g\in H_U$ and a nonempty bounded set $W$ such that
\[
G=\bigsqcup_{n\in\mathbb Z}g^nW.
\]
Moreover, $n\mapsto g^n$ is a quasi-isometry from $\mathbb Z$ with its usual metric to $(G,d_K)$. In particular, $g$ has infinite order, $\langle g\rangle$ has the finitary induced bornology, and $|\Ends(G)|=2$.
\end{lemma}
\begin{proof}
The set $H_U$ is the stabilizer of $[U]$ under left translation, hence a subgroup. The boundary $B\coloneqq\partial U$ is nonempty and bounded. Let $\delta\coloneqq\diam_{d_K}(B)$. If $d_K(B,hB)\le \delta$, then $h\in BK^\delta B^{-1}$, a bounded set. Choose $h\in H_U$ with $d_K(B,hB)>\delta$. The set $hB$ lies entirely in $U$ or entirely in $U^c$. Otherwise a path of length at most $\delta$ between two of its points on opposite sides would meet $B$.

Suppose $hB\subseteq U$. The set $U^c\cap hU^c$ is unbounded because $hU\symdiff U$ is bounded. Any path in $U^c$ crossing from $hU^c$ into $hU$ would meet $hB\subseteq U$. Since $U^c$ is connected, $U^c\subseteq hU^c$. Hence $hU\subsetneq U$, with strictness because equality would imply $hB=B$. Put $g\coloneqq h$.

If $hB\subseteq U^c$, the unbounded set $U\cap hU$ and connectedness of $U$ similarly give $U\subsetneq hU$. Every $b\in B$ is adjacent to $U\subseteq hU$. A point of $B$ outside $hU$ would belong to $hB$, contrary to the separation of $B$ and $hB$. Hence $B\subseteq hU$. Put $g\coloneqq h^{-1}$.

In both cases $g\in H_U$, $gU\subsetneq U$, and $gB\subseteq U\setminus gU$. Thus $W\coloneqq U\setminus gU$ is nonempty and bounded. Strict inclusion shows that $g$ has infinite order. For $j\in\mathbb Z$, put
\[
U_j\coloneqq g^jU,\qquad B_j\coloneqq g^jB,\qquad W_j\coloneqq g^jW.
\]
Then $U_{j+1}\subsetneq U_j$, $W_j=U_j\setminus U_{j+1}$, and $B_{j+1}\subseteq W_j$. The $W_j$ are pairwise disjoint, as are the $B_j$.

If $y\in\bigcap_{n\ge0}U_n$, a finite path from $y$ to a point of $U^c$ would cross every $B_n$, which is impossible. Similarly, a point outside $\bigcup_{n\ge0}U_{-n}$ could not be joined by a finite path to a point of $U$, since that path would cross every $B_{-n}$. Hence the $W_j$ partition $G$.

Define $\ell(y)=j$ for $y\in W_j$. If two adjacent vertices have levels $i<j$, the vertex of level $i$ lies outside $U_j$ and is adjacent to $U_j$. It therefore belongs to $B_j\subseteq W_{j-1}$, so $i=j-1$. Thus $\ell$ is $1$-Lipschitz. Since $\ell(gy)=\ell(y)+1$, for every $n\in\mathbb Z$ we have
\[
 |n|=|\ell(g^n)-\ell(e)|\le |g^n|_K\le |n|\,|g|_K.
\]
By left invariance the orbit map $n\mapsto g^n$ is a quasi-isometric embedding. Its image is coarsely dense because $G=\langle g\rangle W$ and $W$ is bounded. The lower bound shows that every bounded subset of $\langle g\rangle$ is finite, and Lemma~\ref{lem:invariance} identifies $\Ends(G)$ with the two-point end space of $\mathbb Z$.
\end{proof}

\begin{theorem}[Characterization of two-ended groups]\label{thm:two}
For a coarsely geodesic group $G$, the following conditions are equivalent.
\begin{enumerate}
\item $|\Ends(G)|=2$.
\item $G$ contains an infinite cyclic subgroup $H$ of bounded index whose induced bornology is finitary.
\end{enumerate}
\end{theorem}
\begin{proof}
If there are two ends, choose one of the two atoms $[U]$ and use Lemma~\ref{lem:atom} to make $U$ and $U^c$ connected and unbounded. Left translation permutes the two atoms, so $H_U$ has index at most two. It is unbounded, since otherwise $G$ would be bounded. Lemma~\ref{lem:translation} supplies the required cyclic subgroup.

Conversely, such a subgroup is coarsely equivalent to $G$ by Lemma~\ref{lem:bounded-index}, and Lemma~\ref{lem:invariance} gives the two-point end space of $\mathbb Z$.
\end{proof}

The possible numbers of coarse ends agree with the classifications for
large-scale groups \citep{DMR} and for metric ends of transitive graphs
\citep[Corollary~3.15]{KM}.

\begin{corollary}[Number of coarse ends]\label{cor:classification}
A coarsely geodesic group has zero, one, two, or infinitely many coarse ends.
\end{corollary}
\begin{proof}
Suppose $2\le|\Ends(G)|<\infty$. The Boolean algebra $\mathfrak E(G)$ has finitely many atoms. Choose one and apply Lemma~\ref{lem:atom}. Its stabilizer has finite index in the unbounded group $G$, so it is unbounded. Lemma~\ref{lem:translation} gives $|\Ends(G)|=2$.
\end{proof}

Under bounded-geometry hypotheses, Dydak, Ma, and Rashed also obtain a
cyclic subgroup of bounded index. For a two-ended group,
Theorem~\ref{thm:two} requires only coarse geodesicity and specifies
the induced bornology on the subgroup. In a Polish group coarsely
equivalent to $\mathbb R$, one can choose a cobounded undistorted infinite
cyclic subgroup \citep[\S5.11, Theorem~5.57 in the author draft]{Rosendal}.

Bounded index need not be finite. For example, $(\mathbb R,+)$ with its usual bornology is coarsely geodesic and
\[
\mathbb R=\mathbb Z+[0,1),
\]
so $\mathbb Z$ has bounded index. Its induced bornology is finitary. Thus $\mathbb R$ has two coarse ends, although it is not virtually cyclic.

\subsection{CB-generated Polish groups}\label{sec:polish}

We choose generators whose powers are cofinal in the intrinsic bornology.
The generating-set criterion \citep[p.~4 and Theorem~1.2]{Rosendal}
also has a graph interpretation \citep{BDHL}.

\begin{proposition}[Generating sets with cofinal powers]\label{prop:polish-generation}
Every CB-generated Polish group admits a symmetric CB generating set $K$ containing an identity neighborhood such that the powers of $K$ are cofinal in $\CB(G)$. Hence $G$ is coarsely geodesic and satisfies Theorem~\ref{thm:two} and Corollary~\ref{cor:classification}. Local coarse boundedness alone does not imply coarse geodesicity.
\end{proposition}
\begin{proof}
Let $S$ be a symmetric CB generating set containing $e$. Since $G=\bigcup_{n\ge1}S^n$, Lemma~\ref{lem:closure}(2) shows that $G$ is locally CB. Choose a symmetric CB identity neighborhood $V$ and put $K\coloneqq S\cup V$. For a CB set $D$, criterion~\textup{(\ref{crit:cb-set})} in
Section~\ref{sec:cb} gives a finite set $F$ and $m\ge1$ with
$D\subseteq(FV)^m$. For some $r$, $F\subseteq K^r$, whence $D\subseteq K^{(r+1)m}$. Thus the powers of $K$ are cofinal. The group in Example~\ref{ex:discrete-counterexample} is locally CB but has no CB generating set.
\end{proof}

For an unbounded CB-generated Polish group, Propositions~\ref{prop:polish-generation} and~\ref{prop:metric-comparison} give a dense set of $G_\delta$ ends represented by metrically transient rays. By Theorem~\ref{thm:corona-trichotomy}, each corresponding fiber contains a closed copy of $\Nstar$. Since a CB set generates $G$ itself, the second case of Theorem~\ref{thm:component-dichotomy} applies to every fiber, whether or not the end is represented by a ray.

\begin{corollary}\label{cor:generated-components}
For every unbounded CB-generated Polish group $G$ and every $\xi\in\Ends(G)$, the component $q_G^{-1}(\xi)$ contains a closed copy of $\beta\mathbb N$ and has weight $\mathfrak c$ and cardinality $2^{\mathfrak c}$.
\end{corollary}

For example, in the additive group of a separable real Banach space $X$, the CB sets are exactly the norm-bounded sets. One implication follows from the norm metric. For the converse, given a continuous invariant pseudometric, choose a norm ball about zero of finite pseudometric diameter. Every norm-bounded set lies in a finite sum of copies of this ball. Thus the closed unit ball generates $X$ and its powers are cofinal. The group has no coarse ends if $\dim X=0$ and two if $\dim X=1$. If $\dim X\ge2$, the complement of every closed ball is path connected. Subdividing paths shows that it is connected in the Cayley graph for the closed unit ball, so there is just one coarse end.

For CB-generated mapping class groups, Proposition~\ref{prop:polish-generation} and Corollary~\ref{cor:classification} give zero, one, two, or infinitely many coarse ends. Compare Observation~1.1 in the May 2026 preprint of Oh, Qing, and Wu cited in Example~\ref{ex:mcg-concrete}(d). Corollary~\ref{cor:mcg-singleton} treats mapping class groups that are not locally CB.

\section{Bornologies and Bass--Serre actions}\label{sec:trees}

A splitting over a bounded subgroup need not give more than one coarse
end. The following example shows how the orbit map to the Bass--Serre
tree can fail to be bornologous.

\begin{example}[A coarsely geodesic structure on $F_2$ with one end]\label{ex:freecounter}
Let $G\coloneqq F(a,b)$, let $q:G\to\mathbb Z^2$ be abelianization, and put
\[
\B_q\coloneqq\{D\subseteq G:q(D)\text{ is finite}\}.
\]
Put $S=\{0,\pm e_1,\pm e_2\}$ and $K=q^{-1}(S)$. For $n\ge1$, lifting a decomposition in $S^n$ and absorbing the error in $\ker q$ into one factor gives $K^n=q^{-1}(S^n)$. Thus the powers of $K$ are cofinal in $\B_q$. Since $\ker q$ is bounded and the quotient bornology is finitary, $q$ is a coarse equivalence by Lemma~\ref{lem:quotient}. Hence $(F_2,\B_q)$ has one coarse end. In the splitting $F_2=\langle a\rangle*_{\{e\}}\langle b\rangle$ the edge group is bounded, but the powers of $[a,b]\in\ker q$ have unbounded displacement in the Bass--Serre tree. Thus the orbit map is not bornologous.
\end{example}

\needspace{8\baselineskip}
Taking the vertex groups as part of the generating set gives a word metric for which the orbit map is a quasi-isometry.

\begin{proposition}[Word metrics on amalgams and HNN extensions]\label{prop:bass-serre}
\leavevmode
\begin{enumerate}
\item Let $G=A*_C B$ with $[A:C],[B:C]\ge2$, equipped with the bornology generated by powers of $K=A\cup B$. Then $(G,d_K)$ is quasi-isometric to its Bass--Serre tree. It has two coarse ends if both indices are two, and infinitely many otherwise.
\item Let $G=\langle A,t\mid tC_-t^{-1}=C_+\rangle$ be an HNN extension, equipped with the bornology generated by powers of $K=A\cup\{t,t^{-1}\}$. Then $(G,d_K)$ is quasi-isometric to its Bass--Serre tree. It has two coarse ends if $C_-=C_+=A$, and infinitely many otherwise.
\end{enumerate}
\end{proposition}
\begin{proof}
(1) Let $T'$ be the barycentric subdivision of the Bass--Serre tree, with each new edge of length one. Let $m$ be the midpoint of the base edge with stabilizer $C$. Each element of $K$ fixes an endpoint of that edge, so
\[
d_{T'}(m,gm)\le2|g|_K.
\]
A geodesic of length $2r$ from $m$ to $gm$ passes through the midpoints of $r+1$ successive edges of the original tree. Each vertex stabilizer acts transitively on the incident edges. Lifting the successive steps by right multiplication by elements of $A$ or $B$ gives $p\in K^r$ with $pm=gm$. Thus $p^{-1}g\in C\subseteq K$ and
\[
|g|_K\le\tfrac12 d_{T'}(m,gm)+1.
\]
The orbit map is equivariant and every vertex of $T'$ lies within distance one of the orbit, so the map is a quasi-isometry. If both indices are two, the tree is a line. Otherwise one vertex type has degree at least three and the other at least two. This gives arbitrarily many pairwise disjoint unbounded half-trees, each a coarse cut. Apply Lemma~\ref{lem:invariance}.

(2) Let $v$ be the base vertex of the Bass--Serre tree $T$. The subgroup $A$ fixes $v$ and $t^{\pm1}$ move it one edge. Lift a path of length $r$ from $v$ to $gv$ by steps $a_it^{\varepsilon_i}$ with $a_i\in A$ and $\varepsilon_i=\pm1$. This gives $p\in K^{2r}$ with $pv=gv$ and $p^{-1}g\in A$. Hence
\[
d_T(v,gv)\le |g|_K\le2d_T(v,gv)+1.
\]
The action is vertex-transitive, so the orbit map is a quasi-isometry. The degree $[A:C_-]+[A:C_+]$ is two if $C_-=C_+=A$ and at least three otherwise. The half-tree argument in (1) applies.
\end{proof}

For instance, give $\operatorname{BS}(m,n)=\langle a,t\mid ta^mt^{-1}=a^n\rangle$, $m,n\ge1$, the word bornology for $\langle a\rangle\cup\{t,t^{-1}\}$. It has two coarse ends when $m=n=1$ and infinitely many otherwise, including in the ascending case $\operatorname{BS}(1,2)$. For a compact group $P$ and a continuous automorphism $\phi$, the relatively compact bornology on $P\rtimes_\phi\mathbb Z$ is the word bornology for $P$ and the stable letter. The tree is a line, so the group has two coarse ends.

\section{A Stallings-type theorem for Polish groups}\label{sec:stallings}

\subsection{Open splittings and coarse ends}
We use the intrinsic CB bornology throughout this section. For a group $H$ acting on a graph $Y$, write $V(Y)$ for its vertex set, $H_v$ for the stabilizer of a vertex $v$, and $H_a$ for the setwise stabilizer of a geometric edge $a$.

A splitting of a topological group as an amalgamated free product or HNN extension is \emph{open} if its vertex and edge groups are open. The Bass--Serre action on the discrete vertex set is then continuous. An amalgam $A*_C B$ is \emph{nontrivial} if $C$ is proper in both factors. We allow all HNN extensions, even when both associated subgroups equal the base group.

\needspace{6\baselineskip}
\begin{proposition}[Open splittings give coarse cuts]\label{prop:open-splitting}
If a Polish group $G$ admits a nontrivial open amalgamated free product or an open HNN splitting over a subgroup that is CB in $G$, then $|\Ends(G)|>1$.
\end{proposition}
\begin{proof}
The Bass--Serre action on $T$ is continuous and without inversions. In an amalgam, the product of two letters outside the amalgamated subgroup, one from each factor, acts hyperbolically. In an HNN extension the stable letter does so \citep{DD}. Fix such an element $h$, an edge $a$ of its axis and an endpoint $v$ of $a$. The stabilizer $C=G_a$ is conjugate to the edge group, hence open and CB in $G$, and fixes $v$. Removing the interior of $a$ gives half-trees $T_+$ and $T_-$. Put
\[
 A\coloneqq\{x\in G:xv\in T_+\}.
\]

Since $C$ is open, Rosendal's criterion for CB sets
(Section~\ref{sec:cb}) gives, for every CB set $D$,
a finite set $F$ containing $e$ and an integer $m\ge1$ with
$D\subseteq(FC)^m$. Suppose $x\in A$ and $xd\notin A$ for some $d\in D$. Write $d$ as a word in $(FC)^m$ and follow the vertices $xpv$ as $p$ ranges over its successive prefixes. A letter in $C$ leaves the vertex unchanged. Hence $d=psq$ for some $s\in F$ with $xpv$ and $xpsv$ on opposite sides of $a$. The path $xp[v,sv]$ crosses $a$, so $xp$ takes an edge $b$ of $[v,sv]$ onto $a$.

Only finitely many edges $b$ occur as $s$ ranges over $F$. For each such $b$ the set of elements taking $b$ to $a$ is empty or a right coset $Cr_b$. In the latter case
\[
 xd\in Cr_b(F\cup C)^{2m}.
\]
These finitely many CB sets cover $AD\setminus A$, so $A$ is a coarse cut. Finally, the sequences $h^nv$ and $h^{-n}v$ eventually lie in opposite half-trees and escape every bounded subset of $T$. The pseudometric $(x,y)\mapsto d_T(xv,yv)$ is continuous and left invariant. Hence neither $A$ nor its complement is CB.
\end{proof}

For the converse we use the splitting theorem of
\citet[Corollary~3, p.~14 of the Hamburg preprint]{KMtop}.
A group acting transitively on the vertices of a connected locally finite
graph with more than one end splits over a subgroup commensurable with a
vertex stabilizer. For a related criterion for finitely generated groups,
see \citet[Theorem~5.1]{Margolis}. We show that in the setting below the
stabilizers of the resulting tree action are automatically open.

\begin{theorem}[Splittings with a commensurated CB subgroup]\label{thm:polish-stallings}
Let $G$ be a CB-generated Polish group with an open commensurated CB subgroup $U$. The following conditions are equivalent.
\begin{enumerate}
\item $|\Ends(G)|>1$.
\item $G$ has a nontrivial open amalgamated free product or an open HNN splitting over a subgroup that is CB in $G$.
\item As an abstract group, $G$ admits a nontrivial amalgamated free product or an HNN splitting over a subgroup commensurable with $U$.
\end{enumerate}
Every splitting in \textup{(3)} is automatically open. In particular, if $|\Ends(G)|>1$, then $G$ acts continuously without inversions on a simplicial tree with one orbit of geometric edges, no global fixed vertex and open CB edge stabilizers commensurable with $U$.
\end{theorem}

To prove \textup{(1)}$\Rightarrow$\textup{(3)}, we construct a locally
finite Cayley--Abels--Rosendal graph \citep{BDHL}.

\begin{lemma}[A locally finite coset graph]\label{lem:coset-model}
Under the hypotheses of Theorem~\ref{thm:polish-stallings}, there is a finite symmetric set $F\subseteq G$ containing $e$ with $G=\langle U\cup F\rangle$. The graph $X$ with vertex set $G/U$ and edges
\[
\{gU,gfU\}\qquad(g\in G,\ f\in F),
\]
with loops omitted, is connected and locally finite. For $K\coloneqq U\cup F$, the word metric $d_K$ induces the intrinsic coarse structure, the orbit map
\[
p:G\longrightarrow V(X),\qquad p(g)\coloneqq gU,
\]
is a quasi-isometry, and $D\subseteq G$ is CB if and only if $p(D)$ is finite. Moreover, $\Ends(X)$ is the classical graph-end space of $X$.
\end{lemma}
\begin{proof}
Apply Rosendal's criterion to a CB generating set $S$ and the open
subgroup $U$. We obtain a finite set $F$ and an integer $m\ge1$ with
$S\subseteq(FU)^m$. Enlarge $F$ to be symmetric and contain $e$. Then $K=U\cup F$ is CB and generates $G$. For each CB set $D$, the criterion gives a finite $E$ and $n\ge1$ with $D\subseteq(EU)^n$. Since $E\subseteq K^r$ for some $r$, we have $D\subseteq K^{(r+1)n}$.

By symmetry of $F$, the neighbors of $o\coloneqq U$ are the cosets $ufU$ with $u\in U$ and $f\in F\setminus U$. Letters in $F\cap U$ give only loops. For fixed $f\notin U$, two elements $u,u'\in U$ yield the same neighbor if and only if $(u')^{-1}u\in U\cap fUf^{-1}$. Hence
\[
 \deg_X(o)\le\sum_{f\in F\setminus U}[U:U\cap fUf^{-1}]<\infty .
\]
Left multiplication acts transitively with $G_o=U$, so $X$ is locally finite. It is connected since $U\cup F$ generates $G$.

Right multiplication by an element of $K$ moves the image under $p$ by at most one edge. A path of length $r$ from $o$ to $gU$ gives a representative $u_1f_1\cdots u_rf_r\in gU$, leaving a final factor in $U$. Therefore
\[
d_X(o,gU)\le |g|_K\le2d_X(o,gU)+1.
\]
Equivariance and surjectivity make $p$ a quasi-isometry. Bounded vertex sets in $X$ are finite, so CB sets have finite image. Conversely, a set with finite image lies in finitely many left cosets of $U$, hence is CB.

In a connected locally finite graph, coarse cuts are exactly the sets with finite edge boundary. Outside a finite ball containing all boundary endpoints, a cut is a union of components of the complement. There are only finitely many such components for each ball. Thus an ultrafilter on $\mathfrak E(X)$, equivalently an ultrafilter on $\CC(X)$ avoiding finite vertex sets, selects nested infinite components $C_n$ of the complements of the balls of radii $n$ about $o$.

Such a sequence determines a graph end. Choose $x_n\in C_n$ and take a diagonal limit of geodesics from $o$ to $x_n$, using local finiteness. For $n\ge m$ the part of each geodesic beyond distance $m$ lies in $C_m$, so the limiting ray has a tail in every $C_m$. This recovers the ultrafilter since every coarse cut is determined outside some finite ball. The component neighborhoods correspond to the basic clopens, giving the asserted homeomorphism.
\end{proof}

\begin{proof}[Proof of Theorem~\ref{thm:polish-stallings}]
Proposition~\ref{prop:open-splitting} gives \textup{(2)}$\Rightarrow$\textup{(1)}.

\emph{\textup{(1)}$\Rightarrow$\textup{(3)}.}
By Lemmas~\ref{lem:invariance} and~\ref{lem:coset-model}, the connected
locally finite graph $X$ on $G/U$ has more than one graph end. The action is
vertex-transitive, with stabilizer $U$ at the base vertex. By the theorem of Kr\"on and M\"oller recalled above, $G$ splits over
a subgroup commensurable with a conjugate of $U$. Since $U$ is commensurated, this
subgroup is commensurable with $U$ itself.

\emph{\textup{(3)}$\Rightarrow$\textup{(2)} and automatic openness.}
Let $C$ be the edge group of any splitting in \textup{(3)}. It is CB since it is covered by finitely many translates of $U$. Consider the abstract Bass--Serre action on its tree $T$. It has no inversions, one orbit of geometric edges and no global fixed vertex. The last assertion follows from nontriviality in the amalgamated case and from the hyperbolic stable letter in the HNN case \citep{Serre}.

Choose an edge $a$ with $G_a=C$. Its $U$-orbit has size $[U:U\cap C]<\infty$ and spans a finite $U$-invariant subtree. Its center is a vertex or an edge. Since there are no inversions, $U$ fixes a vertex $v$. Choose $g\in G$ with $gv\ne v$. The open subgroup
\[
 U\cap gUg^{-1}
\]
fixes $v$ and $gv$, hence fixes the segment $[v,gv]$ pointwise. By edge transitivity, every edge stabilizer contains a conjugate of this open subgroup. Every vertex is incident to an edge, so all edge and vertex stabilizers are open.
\end{proof}

\subsection{The space of ends and examples}
\needspace{6\baselineskip}
\begin{corollary}[Topology of the coarse end space]\label{cor:cantor-ends}
If a CB-generated Polish group $G$ has an open commensurated CB subgroup, then $\Ends(G)$ is homeomorphic to one of
\[
\varnothing,\qquad \{*\},\qquad \{-,+\},\qquad \{0,1\}^{\mathbb N}.
\]
In particular, an infinite end space has cardinality $2^{\aleph_0}$ and no isolated ends. If $G$ is unbounded, every connected component of $\nu_{\mathrm{CB}}(G)$ contains a closed copy of $\beta\mathbb N$ and has weight $\mathfrak c$ and cardinality $2^{\mathfrak c}$.
\end{corollary}
\begin{proof}
The coset graph construction identifies $\Ends(G)$ with the classical end space of a connected locally finite vertex-transitive graph. This space is compact, metrizable and zero-dimensional. If it has more than two points, none is isolated \citep[Theorem~3.3]{KM}, so it is a Cantor space.

The assertion about the components follows from Corollary~\ref{cor:generated-components}.
\end{proof}

Let $S_\infty$ be the Polish group of permutations of $\mathbb N$ with the topology of pointwise convergence. For finite $F\subseteq\mathbb N$, the pointwise stabilizer $V_F$ has an infinite orbit on the discrete set $\mathbb N\setminus F$, so it is noncompact. These closed subgroups form a neighborhood base at the identity. Hence $S_\infty$ is not locally compact.

Nevertheless, $S_\infty$ is globally CB. The partial bijection $F\cap\sigma^{-1}(F)\to F\cap\sigma(F)$ induced by $\sigma$ determines $V_F\sigma V_F$, so there are only finitely many double cosets. For a finite set $E$ of representatives,
\[
S_\infty=V_FEV_F\subseteq\bigl((E\cup\{e\})V_F\bigr)^2,
\]
so Rosendal's criterion gives the assertion. For any nonempty countable set $\Lambda$, a basic neighborhood in $S_\infty^\Lambda$ restricts only finitely many coordinates. Applying the same argument in those coordinates shows that the product is globally CB. It contains a closed copy of $S_\infty$, so it is not locally compact.

\begin{example}[A two-ended semidirect product defined by the shift]\label{ex:wreath}
Let $B=S_\infty^{\mathbb Z}$ and let $\alpha$ be the coordinate shift. In the Polish group $G=B\rtimes_\alpha\mathbb Z$, the subgroup $U=B\times\{0\}$ is open, globally CB and normal, hence commensurated. The CB set $U\cup\{(e,1)\}$ generates $G$. Since $B$ is closed in $G$ and is not locally compact, neither is $G$.

The center distinguishes $G$ from $B\times\mathbb Z$. Indeed, $S_\infty$ and hence $B$ have trivial center. If $(b,n)$ is central in $G$, then $\operatorname{Ad}(b)\circ\alpha^n=\mathrm{id}$ on $B$. Inner automorphisms of $B$ preserve each coordinate subgroup, whereas every nonzero power of $\alpha$ moves them. Thus $n=0$ and $b$ is central in $B$, so $b=e$. The direct product has a central copy of $\mathbb Z$.

For $F\coloneqq\{e,(e,1),(e,-1)\}$, the coset graph on $G/U$ is a bi-infinite line, so $G$ has two coarse ends. Its open HNN splitting is
\[
G=\langle U,t\mid tut^{-1}=\alpha(u)\ (u\in U)\rangle,
\]
with noncompact CB edge subgroup $U$.
\end{example}

\begin{example}[A commensurated CB subgroup that is not normal]\label{ex:tree-semidirect}
Let $T$ be the $3$-regular tree, let $H\coloneqq\Aut(T)$ with pointwise convergence on $V(T)$, and let $B\coloneqq S_\infty^{V(T)}$. The action
\[
(h\cdot\varphi)(v)\coloneqq\varphi(h^{-1}v)
\]
is continuous and gives a Polish semidirect product
\[
G\coloneqq B\rtimes H.
\]
The closed subgroup $B$ is not locally compact, so neither is $G$. Fix $v_0\in V(T)$ and put $U=B\rtimes H_{v_0}$.

Since $H_{v_0}$ is compact open in $H$, the subgroup $U$ is open in $G$. A continuous left-invariant pseudometric $d$ on $G$ is bounded on $B$ by global coarse boundedness and on $H_{v_0}$ by compactness. Thus $d(e,bk)\le d(e,b)+d(e,k)$ shows that $U=BH_{v_0}$ is CB in $G$.

Let $\pi:G\to H$ be the quotient map. For $g=(\varphi,h)$,
\[
gUg^{-1}=\pi^{-1}(H_{hv_0})=B\rtimes H_{hv_0}.
\]
Consequently,
\[
[U:U\cap gUg^{-1}]
 =[H_{v_0}:H_{v_0}\cap H_{hv_0}]<\infty,
\]
and the corresponding index in $gUg^{-1}$ is also finite, since compact vertex stabilizers have finite orbits on $V(T)$. Thus $U$ is commensurated. Distinct vertices of $T$ have distinct stabilizers, so $U$ is not normal.

Choose involutions $s_1,s_2,s_3\in H\le G$ interchanging $v_0$ with its three neighbors, respectively. Following paths in $T$ shows that the subgroup generated by $H_{v_0}$ and these involutions is vertex-transitive. Since it contains $H_{v_0}$, it equals $H$. Thus $U\cup\{s_1,s_2,s_3\}$ is a CB generating set for $G$. For $F=\{e,s_1,s_2,s_3\}$ the coset graph is $T$, so
\[
\Ends(G)\cong\Ends(T)\cong\{0,1\}^{\mathbb N}.
\]

For an edge $a_0=\{v_0,v_1\}$, write $H_{(v_0,v_1)}=H_{v_0}\cap H_{v_1}$ for its pointwise stabilizer. The action on the barycentric subdivision has a one-edge quotient and gives the open splitting
\[
G\cong
(B\rtimes H_{v_0})
*_{\,B\rtimes H_{(v_0,v_1)}}
(B\rtimes H_{a_0}).
\]
The edge subgroup is open and CB by compactness and openness of $H_{(v_0,v_1)}$ and coarse boundedness of $B$. It is noncompact since it contains the closed subgroup $B$.
\end{example}

The full Higson corona has two components in Example~\ref{ex:wreath} and a Cantor space of components in Example~\ref{ex:tree-semidirect}. By Corollary~\ref{cor:cantor-ends}, each component in either example contains a closed copy of $\beta\mathbb N$ and has cardinality $2^{\mathfrak c}$.

For a compactly generated totally disconnected locally compact Polish group, take a compact open subgroup $U$. Any two compact open subgroups are commensurable, and every open CB subgroup is compact. Thus Theorem~\ref{thm:polish-stallings} recovers the Stallings--Abels
splitting criterion \citep{Stallings,Abels} in the form given by
\citet[Theorem~A]{Castellano}. For a product $P\times\Gamma$ with $P$ globally CB and Polish and $\Gamma$ finitely generated and discrete, taking $U=P\times\{e\}$ gives $\Ends(P\times\Gamma)\cong\Ends(\Gamma)$.

\needspace{13\baselineskip}
\subsection{Two coarse ends without a splitting}
The connected group $\mathbb R$ has two coarse ends and no proper open subgroup. Even the existence of an open CB subgroup does not suffice for the converse of Proposition~\ref{prop:open-splitting}. The group $\Aut_{\mathbb Z}(\mathbb Q)$ of order automorphisms of
$\mathbb Q$ commuting with unit translation has two coarse ends and
an open CB subgroup, yet its underlying abstract group has Serre's
property~\textup{(FA)}. Thus every action without inversions on a simplicial tree fixes a vertex.

This group is coarsely equivalent to $\mathbb Z$ and has no open
commensurated CB subgroup
\citep[Proposition~5.13 and Example~5.14 in the author draft]{Rosendal}.
For continuous tree actions the fixed-point conclusion follows from
coarse property~\textup{(T)}, proved for this group by \citet{TW}.
See the discussion after Corollary~5.8 on p.~29 of
\href{https://arxiv.org/pdf/2212.04900v1}{their first preprint version}. Indeed, the signed edge chain from a vertex $v$ to $gv$ defines a cocycle $b(g)$ with $\|b(g)\|^2=d_T(v,gv)$. Continuity makes $b$ bounded on CB sets, so the associated affine isometric action is controlled and has a fixed point by their Hilbert space fixed-point theorem. Hence $Gv$ is bounded.

For arbitrary actions, uncountable strong cofinality of a point stabilizer gives an orbit bound directly.

\begin{proposition}[A two-ended Polish group with Serre's property \textup{(FA)}]\label{prop:periodic-orders}
Let
\[
 G=\Aut_{\mathbb Z}(\mathbb Q)
   \coloneqq\{g\in\Aut(\mathbb Q,<):g(x+1)=g(x)+1
                         \text{ for all }x\in\mathbb Q\}
\]
with the topology of pointwise convergence on the discrete set $\mathbb Q$. Then $G$ is a CB-generated Polish group with two coarse ends and an open CB subgroup. Its underlying abstract group has property~\textup{(FA)}. In particular, $G$ admits neither a nontrivial amalgamated free product decomposition nor an HNN splitting, and has no open commensurated CB subgroup.
\end{proposition}
\begin{proof}
The order and translation conditions define a closed subgroup of the Polish permutation group of $\mathbb Q$. Write $z(x)\coloneqq x+1$, $t(x)\coloneqq x+1/2$ and $U\coloneqq\{g\in G:g(0)=0\}$. The subgroup $U$ is open, and $z$ is central.

\emph{Bounds on the stabilizer.}
Restriction to $D=(0,1)\cap\mathbb Q$ identifies $U$ with $\Aut(D,<)$. Every order automorphism of $D$ extends uniquely by fixing the integers and repeating on each unit interval. Since $D$ is order-isomorphic to $\mathbb Q$, the theorem of
\citet{DrosteHolland} gives uncountable strong cofinality of $U$
\citep[see also][Corollary~1.8 in the preprint]{Hyde}.

Hence every left-invariant pseudometric $\rho$ on $U$ is bounded, even without continuity. Indeed, the symmetric sets
\[
 E_n\coloneqq\{u\in U:\rho(e,u)\le n\},\qquad n\ge1,
\]
increase to $U$ and satisfy $E_nE_n\subseteq E_{2n}$. Uncountable strong cofinality forces $E_N=U$ for some $N$. Restricting continuous left-invariant pseudometrics from $G$ shows that $U$ is CB in $G$.

\emph{Coset representatives for $\langle z\rangle$.}
The group $U$ acts transitively on $D$, so
\[
 W\coloneqq\{g\in G:0\le g(0)<1\}=U\cup UtU.
\]
Indeed, if $g(0)\in D$, choose $u\in U$ with $u(1/2)=g(0)$. Then $(ut)^{-1}g\in U$. Thus $W$ is CB, and $z^{-\lfloor g(0)\rfloor}g\in W$ gives $G=\langle z\rangle W$. In particular, $G$ is CB generated. The orbit of $1/2$ under $U$ also shows that $U$ is not commensurated, since
\[
 [U:U\cap tUt^{-1}]=|D|=\aleph_0 .
\]

\emph{The cyclic subgroup.}
Subadditivity of the ceiling function gives the triangle inequality for the metric $\delta(p,q)=\lceil |p-q|\rceil$ on $\mathbb Q$. Each $g\in G$ preserves the inequalities $p-k\le q\le p+k$ in both directions for every integer $k\ge0$, so $\delta$ is $G$-invariant. Hence
\[
 d(g,h)\coloneqq\delta(g(0),h(0))
\]
is a continuous left-invariant pseudometric with $d(e,z^n)=|n|$. Thus the induced bornology on $\langle z\rangle$ is finitary. The equality $G=\langle z\rangle W$ gives bounded index, so Lemmas~\ref{lem:bounded-index} and~\ref{lem:invariance} give $|\Ends(G)|=2$.

\emph{The fixed point.}
Let the abstract group $G$ act without inversions on a simplicial tree $T$. For $a\in G$ put $\ell(a)=\min_{v\in V(T)}d_T(v,av)$. This translation length is a nonnegative integer and satisfies $\ell(a^n)=n\ell(a)$ for $n\ge1$ by the classification of tree automorphisms \citep[Chapter~I, \S6.4]{Serre}. The translation $x\mapsto x+1/n$ is an $n$th root of $z$ in $G$. Thus every positive integer divides $\ell(z)$, so $\ell(z)=0$. Choose a vertex $v$ fixed by $z$. Since $z$ is central,
\[
 Gv=\langle z\rangle Wv=Wv .
\]
Apply the stabilizer bound to $\rho(u,u')\coloneqq d_T(uv,u'v)$ on $U$. If $d_T(v,uv)\le N$ for all $u\in U$, then $W=U\cup UtU$ gives
\[
 \sup_{g\in G} d_T(v,gv)
 =\sup_{w\in W}d_T(v,wv)
 \le 2N+d_T(v,tv).
\]
The bounded orbit $Gv$ attains its diameter because vertex distances are integers. The midpoint of a diameter is its unique circumcenter in the geometric realization of $T$, hence is fixed by $G$. If it is an edge midpoint, both endpoints are fixed because the action has no inversions. This proves property~\textup{(FA)}.

The Bass--Serre action of a nontrivial amalgam or an HNN extension has no fixed vertex, so $G$ admits no such splitting, even abstractly. Since $G$ has two coarse ends, Theorem~\ref{thm:polish-stallings} excludes every open commensurated CB subgroup.
\end{proof}

\needspace{13\baselineskip}
\section*{Statements and Declarations}
\noindent\textbf{Funding.} This research received no external funding.

\noindent\textbf{Competing interests.} The author declares no competing interests.

\noindent\textbf{Data availability.} No datasets were generated or analyzed in this study.

\noindent\textbf{Use of generative AI tools.} The author used OpenAI's ChatGPT for literature searches, exposition, proof checking and \LaTeX{} preparation throughout the manuscript. It also assisted in formulating and drafting mathematical arguments, including the local oscillation estimate, the localization and component results, the free-group example and the conjugate-intersection criterion in Section~\ref{sec:one-ended}, and the automatic openness and property~\textup{(FA)} arguments in Section~\ref{sec:stallings}. The author takes responsibility for the mathematical statements, proofs and references.

\end{document}